\documentclass[reqno]{amsart}

\usepackage{amsmath, amscd, amssymb, amsthm}
\usepackage{latexsym}
\usepackage{amsfonts}
\usepackage{graphicx}
\usepackage[all,cmtip]{xy}
\usepackage[colorlinks,linkcolor=blue,breaklinks=true,urlcolor=blue,citecolor=blue,anchorcolor=blue,pagebackref]{hyperref}%
\usepackage{geometry}
\newtheorem{theorem}{Theorem}%[section]
\newtheorem{lemma}{Lemma}
\newtheorem{corollary}[theorem]{Corollary}
\newtheorem*{flowcorollary}{Corollary}
\newtheorem{remark}{Remark}
\newtheorem{proposition}{Proposition}

\newtheorem{conjecture}{Conjecture}

\newcommand{\R}{{\mathbb R}}

\renewcommand*\backref[1]{}
\renewcommand*\backrefalt[4]{ \ifcase #1 \or (cited on page #2) \else (cited on pages #2) \fi}%(no citations)

\newcommand{\be}{\begin{equation}}
\newcommand{\ee}{\end{equation}}
\newcommand{\bea}{\begin{eqnarray}}
\newcommand{\eea}{\end{eqnarray}}

\newcommand{\tr}{\mathrm{tr}}

\newcommand{\re}{\mathrm{Re}}

\newcommand{\vs}{\vspace{0.5cm}}

\newcommand{\vsv}{\vspace{0.12cm}}

\def\XXint#1#2#3{{\setbox0=\hbox{$#1{#2#3}{\int}$ }
\vcenter{\hbox{$#2#3$ }}\kern-.6\wd0}}

\newcommand{\dbar}{\overline{\partial}}
\newcommand{\ddbar}{\sqrt{-1}\partial\overline{\partial}}
\expandafter\providecommand\csname subjclassname@2020\endcsname
  {\textup{2020} Mathematics Subject Classification}
\allowdisplaybreaks[1]
\begin{document}

\title[Fino-Vezzoni conjecture in arbitrary dimension]{Fino-Vezzoni conjecture in arbitrary dimension}

\author{Shuwen Chen}
\address{Shuwen Chen. School of Mathematical Sciences, Chongqing Normal University, Chongqing 401331, China}
\email{{3153017458@qq.com}}

\author{Fangyang Zheng}
\address{Fangyang Zheng. School of Mathematical Sciences, Chongqing Normal University, Chongqing 401331, China}
\email{20190045@cqnu.edu.cn; franciszheng@yahoo.com}
\thanks{Zheng is the corresponding author and is partially supported by National Natural Science Foundation of China
with the grant No. 12471039 and 12626201.}


\begin{abstract}
In this paper, we prove the Fino-Vezzoni Conjecture in arbitrary dimension, namely, any compact complex manifold which admits a balanced Hermitian metric and a pluriclosed Hermitian metric must admit a K\"ahler metric. The two given metrics are allowed to be different. To prove it, we consider in the Aeppli class of the pluriclosed metric the average of the logarithm of the volume form, with respect to an arbitrary smooth probability volume form $\mu$, and show that its supremum is equal to the logarithm of the supremum of the volume. We then choose a sequence of such $\mu$ and a sequence of nearly maximizing metrics, for which a suitable truncation has small exterior derivative with respect to a fixed metric. The key estimate is obtained by comparing the variation along a perturbed pluriclosed flow with a differential inequality for the logarithm of the trace. In the limit we obtain a closed positive $(1,1)$-current, whose absolutely continuous part has determinant bounded from below by a positive constant. The conjecture then follows from the theorems of Boucksom-Guedj-Lu and Chiose.
\end{abstract}

\maketitle

\tableofcontents

\section{Introduction}\label{intro}

A basic question in non-K\"ahler geometry is to what extent different types of special Hermitian metrics can coexist on the same compact complex manifold. The following conjecture was raised by Fino and Vezzoni (\cite[Problem 3]{FV15}, \cite{FV16}):

\begin{conjecture}[{\bf Fino-Vezzoni} \cite{FV15, FV16}] \label{conj1}
Let $M^n$ be a compact complex manifold. If $M^n$ admits a balanced Hermitian metric and a pluriclosed Hermitian metric, then it must admit a K\"ahler metric.
\end{conjecture}

Here a Hermitian metric $g$ on $M^n$, with fundamental form $\omega$, is said to be {\em balanced} if $d(\omega^{n-1})=0$, and is said to be {\em pluriclosed} (or {\em SKT}) if $\partial \dbar \omega =0$. Both conditions are natural generalizations of the K\"ahler condition $d\omega =0$. If a metric $g$ is both balanced and pluriclosed, then $g$ must be K\"ahler by a theorem of Alexandrov and Ivanov \cite{AI} (see also \cite{LiZ}, or Lemma \ref{lemma1} below). So the point of the conjecture is that the balanced metric and the pluriclosed metric are allowed to be different from each other. Note also that the conjecture is non-trivial only when $n\geq 3$: for $n=1$ any metric is K\"ahler, while for $n=2$ any balanced metric is already K\"ahler.

The conjecture has been confirmed in many special cases. Verbitsky \cite{Verbitsky} proved it for twistor spaces, and Chiose \cite{Chiose} proved it for manifolds in Fujiki's class ${\mathcal C}$, namely, those bimeromorphic to compact K\"ahler manifolds. It is also known for some non-K\"ahler Calabi-Yau threefolds by the work of Fu, Li, and Yau \cite{FuLiYau}, for generalized Calabi-Gray manifolds by the work of Fei \cite{Fei}, and for Oeljeklaus-Toma manifolds by the work of Otiman \cite{Otiman}. Zhao and Zheng \cite{ZZ-pluriclosed} showed that a compact manifold with a non-K\"ahler Bismut K\"ahler-like metric cannot admit any balanced metric.

For compact quotients of Lie groups by discrete subgroups, equipped with left-invariant complex structures, the conjecture can be reduced to a question on the Lie algebra by the averaging trick of Fino-Grantcharov \cite{FG04} and Ugarte \cite{Ugarte}. This question has been studied extensively. We refer the reader to \cite{FV15, FV16, AN} for nilmanifolds, \cite{FGV, Podesta, GPodesta} for semisimple Lie groups, \cite{FP1, FP2, FP3} for the almost abelian and the almost nilpotent solvable cases, and \cite{FSwann22, FSwann, FusiG} for $2$-step solvable Lie algebras. When the Lie algebra contains an abelian ideal of codimension $2$, the conjecture was proved by Li and Zheng \cite{LiZ} when the ideal is invariant under the complex structure, and by Cao and Zheng \cite{CaoZ} in general. More recently, Kwong \cite[Theorem C]{Kwong} proved the conjecture for compact discrete quotients of homogeneous complex manifolds with compact isotropy, while we proved the conjecture for balanced Bismut torsion-parallel manifolds in \cite{CZ}, and for all compact manifolds admitting a Hermitian connection with parallel torsion in \cite[Theorem 1.2]{CZP}. In each of these three papers, one maximizes a determinant in a {\em finite-dimensional} space of invariant or parallel tensors, and the first variation at the maximum gives the balanced condition. Variational characterizations of K\"ahler metrics amongst pluriclosed or balanced metrics were studied by Dinew and Popovici \cite{DP}. See also \cite{FVflow} and \cite{Kwong} for results obtained through the pluriclosed flow, and \cite{Zheng} for a survey on the conjecture.

In dimension $3$, Ren and Tang \cite[Corollary 1.2]{RT} recently established the conjecture by a cohomological criterion. In this dimension, the pluriclosed form $\omega$ itself gives a $\partial \dbar$-closed form of bidegree $(n-2,n-2)$, which is used in an intersection pairing. For $n\geq 4$ this is no longer the case, since
$$ \partial \dbar (\omega^{n-2}) = (n-2)(n-3)\, \partial \omega \wedge \dbar \omega \wedge \omega^{n-4} $$
is in general non-zero (see Remark \ref{remark1} at the end of this section).

The main purpose of this article is to prove the conjecture in all dimensions:

\begin{theorem} \label{thm1}
Let $M^n$ be a compact complex manifold. If $M^n$ admits a balanced Hermitian metric $h$ and a pluriclosed Hermitian metric $g_0$, then $M^n$ admits a K\"ahler metric.
\end{theorem}

The conclusion concerns the complex manifold $M^n$.
In general, neither $h$ nor $g_0$ need be K\"ahler.
Combining Theorem \ref{thm1} with a recent result of Streets
\cite[Theorem~1.3]{SKahler}, we obtain the following consequence
for the pluriclosed flow of Streets and Tian \cite{ST}.

\begin{flowcorollary}
Let $M^n$ be a compact complex manifold admitting a balanced metric and a pluriclosed metric.
Suppose that $c_1(M)=0$ in $H^2(M,\R)$.
Then the pluriclosed flow starting from any pluriclosed metric $\omega_0$ on $M^n$ exists for all time and converges smoothly to the unique Ricci-flat K\"ahler metric in the Aeppli class of $\omega_0$.
\end{flowcorollary}

This proves Conjecture~1.2 of Fino and Vezzoni \cite{FVflow}. In dimension $3$, Ren and Tang \cite[\S 8.1]{RT} obtained the same conclusion by combining their Corollary~1.2 with Streets' theorem.
Even without the assumption on $c_1(M)$, Theorem~\ref{thm1} and \cite[Theorem~1.1]{SKahler} show that the maximal existence time for any pluriclosed initial metric on such a manifold is determined by the positive Aeppli cone, as conjectured by Streets and Tian \cite[Conjecture~5.2]{STreg}.

Let us describe the variational problem behind our proof. Since each connected component of $M^n$ can be treated separately, {\em from now on we will assume that $M^n$ is connected and $n\geq 2$, and we fix the balanced metric $h$ and the pluriclosed metric $g_0$ on $M^n$, with fundamental forms $\omega_h$ and $\omega_0$, respectively.} Multiplying $h$ and $g_0$ by positive constants if necessary, we may also assume that
\begin{equation} \label{normal}
\int_M \omega_h^n =1, \ \ \ \ \ \ \int_M (\tr_hg_0)\, \omega_h^n = 1.
\end{equation}
Consider the set
\begin{equation*}
{\mathcal H} = \{ \, \omega_0 + (da)^{1,1} > 0 \, \mid \, a \ \mbox{is a smooth real $1$-form on} \ M^n \}
\end{equation*}
of all positive smooth forms in the Aeppli class of $\omega_0$. For a Hermitian metric $g$ with fundamental form $\omega_g$, we will simply write $g\in {\mathcal H}$ when $\omega_g\in {\mathcal H}$. Since $(da)^{1,1} = \partial a^{0,1} + \dbar a^{1,0}$, any $g\in {\mathcal H}$ is pluriclosed. Let $V$ be the supremum of $\int_M\omega_g^n$ for all $g\in {\mathcal H}$. Given any smooth positive volume form $\mu$ on $M^n$ with $\int_M \mu =1$, let us consider the functional
\begin{equation} \label{functional}
E_{\mu}(g) = \int_M \Big( \log \frac{\omega_g^n}{\mu}\Big) \,\mu , \ \ \ \ \ \ g\in {\mathcal H}.
\end{equation}
We will write $\sup E_{\mu}$ for its supremum on ${\mathcal H}$. The reason for considering this functional is the following. If $g(t)$ is a curve in ${\mathcal H}$ with $g(0)=g$ and $\frac{d}{dt}|_{t=0}\, \omega_{g(t)} =(da)^{1,1}$, then
$$ \frac{d}{dt}\Big|_{t=0} E_{\mu}(g(t)) \, = \, n\int_M (da)^{1,1} \wedge \frac{\mu}{\omega_g^n}\, \omega_g^{n-1} \, = \, n\int_M da \wedge \frac{\mu}{\omega_g^n}\, \omega_g^{n-1} . $$
If $E_{\mu}$ attains its maximum on ${\mathcal H}$ at a smooth metric $g$, then the form $\frac{\mu}{\omega_g^n}\, \omega_g^{n-1}$ is closed. Thus $g$ is pluriclosed and conformally balanced, hence K\"ahler (see Lemma~\ref{lemma13} below). The difficulty is that we do not know a priori whether the supremum is attained by a smooth metric.

For a positive $(1,1)$-current $P$ on $M^n$, we will denote by $P_{ac}$ its absolutely continuous part, which is a semi-positive $(1,1)$-form with $L^1$ coefficients. Our second theorem, from which Theorem \ref{thm1} will be deduced, is the following:

\begin{theorem} \label{thm2}
Let $M^n$ be a connected compact complex manifold with $n\geq 2$, and let $h$ be a balanced metric and $g_0$ be a pluriclosed metric on $M^n$, normalized by (\ref{normal}). Then the following hold:
\begin{enumerate}
\item The supremum $V$ is finite, and $\sup E_{\mu} = \log V$ for any smooth positive volume form $\mu$ with $\int_M\mu =1$.
\item There exists a closed positive $(1,1)$-current $P$ on $M^n$ such that
$$ \int_M P\wedge \omega_h^{n-1} \, \leq \, \int_M \omega_0 \wedge \omega_h^{n-1}, \ \ \ \ \ \mbox{and} \ \ \ \ (P_{ac})^n \, \geq \, \frac{V}{16}\, \omega_h^n \ \ \ \mbox{almost everywhere}.$$
\end{enumerate}
\end{theorem}

Part (i) implies that $M^n$ has the {\em bounded mass property} in the sense of Boucksom, Guedj and Lu \cite{BGL}, while part (ii) gives us a closed positive current with positive non-pluripolar mass. By \cite[Corollary 3.23]{BGL}, these two facts together imply that $M^n$ belongs to Fujiki's class ${\mathcal C}$. Since $M^n$ admits a pluriclosed metric, it is K\"ahlerian by the theorem of Chiose \cite[Theorem 2.2]{Chiose}, and Theorem \ref{thm1} is proved. The details will be given in \S \ref{sec10}. We would like to point out that the lower bound in part (ii) is on the determinant of $P_{ac}$ only, and it does not give any lower bound on the smallest eigenvalue of $P_{ac}$.

\vspace{0.2cm}

\noindent {\bf Idea of the proof.} To study a maximizing sequence for $E_{\mu}$, we would like to deform each metric within ${\mathcal H}$. A natural flow to consider is the pluriclosed flow of Streets and Tian \cite{ST}. It preserves the pluriclosed condition, but in general the Aeppli class varies along the flow (see \cite[\S 5]{STreg}). We therefore add a fixed $(1,1)$-form determined by $\mu$. The resulting twisted flow stays in ${\mathcal H}$. Denote by $T$ the torsion tensor of the Chern connection of $g$, and by $\eta$ Gauduchon's torsion $1$-form. Along the twisted flow we have
\begin{equation} \label{introvariation}
\frac{d}{dt} E_{\mu}(g(t)) = \int_M \Big( \frac{1}{2} |T|^2_g + \Big| \eta + \partial \log \frac{\omega_g^n}{\mu}\Big|^2_g \Big) \, \mu \ \geq 0.
\end{equation}
Thus the integral in time of the right hand side of (\ref{introvariation}) is bounded by $\sup E_{\mu}-E_{\mu}(g(0))$. In making use of this observation we encounter two difficulties.

The first one is that the mass identity (\ref{mass}) below only gives us a bound on the integral of $\tr_hg$, while (\ref{introvariation}) involves the inverse of $g$. To deal with it, we fix $\mu$ and consider the dual measure of the variational problem, which is a positive measure with values in Hermitian matrices. Its absolutely continuous part gives us a measurable Hermitian metric $\hat{g}$, and any maximizing sequence for $E_{\mu}$ converges to $\hat{g}$ in measure. In order to use (\ref{introvariation}), we have to show that the singular part of the dual measure is zero. To do so, we take a near maximum $g$, replace it by $(1-\delta )g+\delta g_0$, and run the flow for a time proportional to $\delta$. The solution to the heat equation along the flow provides us with a cut-off function, which separates the two parts of the measure. This allows us to improve the error from $O(\delta)$ to $o(\delta)$ and prove part (i) of Theorem~\ref{thm2}.

The second one is that the norm $|T|_g$ in (\ref{introvariation}) is taken with respect to the varying metric $g$. On the set where $\tr_hg$ is large, it does not control $\partial \omega_g$ with respect to the fixed metric $h$. Here we will use the freedom in the choice of $\mu$. Write
$$ \mu = w\, \omega_h^n, \ \ \ \ S=1+\tr_hg , \ \ \ \ r=\log S, \ \ \ \ v= \frac{w}{S}. $$
We now perturb the twisted flow so that the first variation of $E_{\mu}$ contains the same mixed term as the integral of a Chern-Lu type inequality for $r$ (see (\ref{lower}) and (\ref{pert}) below). Combining the two, we get a weighted estimate on $\partial r$, with an extra term which depends on the choice of $w$. We then use a finite-dimensional approximation argument to choose a sequence of densities for which the extra term is bounded above and the corresponding functions $v$ converge in $L^1$ to a positive constant. The resulting estimate on $\partial r$ is just enough to bound the exterior derivative of a truncation of $\omega_g$, and in the limit we get the current $P$ in part (ii) of Theorem \ref{thm2}.

\vspace{0.2cm}

\noindent {\bf The pluriclosed flow.} Let us recall briefly the results on the pluriclosed flow which are most relevant to our proof.
In terms of the Ricci form $\rho_B$ of the Bismut connection \cite{Bismut}, the flow of Streets and Tian \cite{ST} is given by
\begin{equation*}
\frac{\partial}{\partial t}\omega_g=-\rho_B^{1,1}(g).
\end{equation*}
It reduces to the K\"ahler-Ricci flow when the initial metric is K\"ahler.

For the standard pluriclosed flow, Streets \cite{Streets} combined the metric, its inverse and an evolving torsion potential into a Hermitian matrix $W$ of determinant one.
Under two-sided bounds on $W$, he obtained a H\"older estimate by an argument of Evans-Krylov type \cite{Evans,Krylov} and then derived higher order estimates.
Jordan and Streets \cite{JS} expressed the evolution of the generalized metric in terms of its Chern curvature and obtained a local Calabi-type estimate.

A key step in our proof is to obtain a quantitative short-time existence estimate for the perturbed flow (\ref{flow}).
For fixed $w$, if $g(0)\in{\mathcal H}$ and $g(0)\geq\delta g_0$ with $0<\delta\leq 1$, we show that the solution exists on $[0,a_w\delta]$ and $\tr_g g_0$ is bounded above by $2n/\delta$ there. The constant $a_w>0$ is independent of $\epsilon\in[0,1]$ and of the initial metric.
It is crucial here that we need no upper bound on $g(0)$ or bounds on its derivatives, since none are available for our maximizing sequences.

We choose the perturbation so as to produce the desired mixed term in the first variation of $E_\mu$ and still control the extra terms in the evolution of the generalized metric.
The key observation is that the terms arising from differentiating the coefficient of the perturbation combine into a difference of two squares when the evolution equations for the metric and the torsion potential are taken together (see Step~4 in the proof of Lemma~\ref{lemma5}).
We use this cancellation to derive~(\ref{Gineq}).

\vspace{0.2cm}

The article is organized as follows. In \S \ref{sec2} we fix our notation and collect some basic identities for pluriclosed metrics. In \S \ref{sec3} we introduce the dual measure of the variational problem. In \S\ref{sec4} we prove the short-time estimate for the twisted flow and its perturbation (Proposition~\ref{prop1}). In \S \ref{sec5} we show that the dual measure is absolutely continuous, and in \S \ref{sec6} we prove part (i) of Theorem \ref{thm2}. In \S \ref{sec7} we establish the inequality for $\log S$ and compare it with the variation along the perturbed flow. The consequence for a fixed density $w$ is given in \S \ref{sec8}, and the densities are chosen in \S \ref{sec9}. Finally, in \S \ref{sec10} we prove part (ii) of Theorem \ref{thm2}, and complete the proof of Theorem \ref{thm1}. Except for the results which we quote with references, the argument is self-contained. On a first reading one may take Proposition~\ref{prop1} for granted and skip the rest of \S\ref{sec4}.

We end this section with two remarks.

\begin{remark} \label{remark1}
For $n\geq 4$, the form $\partial \omega \wedge \dbar \omega \wedge \omega^{n-4}$ of a pluriclosed metric can be non-zero even on a flat complex torus. To see this, let $\omega_h$ be the standard flat K\"ahler form on a complex torus, and $(z_1, \ldots , z_n)$ be the standard coordinates in a small ball centered at the origin. Let $\chi$ be a smooth function with compact support in the ball which is equal to $1$ near the origin, and let $a$ be the real $1$-form with $a^{1,0}=\chi z_1\overline{z}_3 dz_2$. For $t>0$ sufficiently small, $\omega = \omega_h +t(da)^{1,1}$ is the fundamental form of a pluriclosed metric. At the origin we have $\omega =\omega_h$ and $\partial \omega = -t\, dz_1\wedge dz_2\wedge d\overline{z}_3$, hence $\partial \omega \wedge \dbar \omega \wedge \omega^{n-4} \neq 0$ at the origin.
\end{remark}

\begin{remark} \label{remark2}
In Theorem \ref{thm2} the connectedness of $M^n$ is needed, even for part (i). Suppose $M^n$ has connected components $M_1, \ldots , M_k$. Write $p_i=\mu (M_i)$ and let $V_i$ be the supremum of the volume on $M_i$. Since metrics on different components can be chosen independently, by applying part (i) to $\frac{1}{p_i}\mu|_{M_i}$ on each $M_i$ we get
$$ V=\sum_i V_i, \ \ \ \ \ \sup E_{\mu} =\sum_i p_i \log \frac{V_i}{p_i}. $$
So $\sup E_{\mu}=\log V$ if and only if $p_i=V_i/V$ for all $i$.
\end{remark}

\vspace{0.3cm}

\section{Preliminaries}\label{sec2}

We follow the notation and terminology of \cite{CaoZ}, \cite{CZ}, and \cite{GZ}. Let $(M^n,g)$ be a Hermitian manifold. We will write $g=\langle , \rangle $ and extend it bilinearly over ${\mathbb C}$. Denote by $\nabla$ the Chern connection of $g$, and by $T$ and $R$ its torsion and curvature tensors, respectively.

Let $e=\{ e_1, \ldots , e_n\}$ be a local unitary frame of type $(1,0)$ tangent vectors, with dual coframe $\varphi = \{ \varphi_1, \ldots , \varphi_n\}$. The components of $T$ and $R$ are given by
\begin{equation*}
T(e_i, \overline{e}_j)=0, \ \ \ \ T(e_i,e_k) = \sum_j T^j_{ik} e_j, \ \ \ \ R_{i\overline{j}k\overline{\ell}} = \langle R(e_i, \overline{e}_j)e_k, \, \overline{e}_{\ell} \rangle .
\end{equation*}
Clearly $T^j_{ik}=-T^j_{ki}$, and $g$ is K\"ahler if and only if $T=0$. We will write
$$ |T|^2_g = \sum_{i,j,k=1}^n |T^j_{ik}|^2 . $$
The fundamental form of $g$ is $\omega =\sqrt{-1}\sum_i \varphi_i \wedge \overline{\varphi}_i$, and Gauduchon's torsion $1$-form $\eta$ is given by
\begin{equation*}
\eta = \sum_i \eta_i \varphi_i, \ \ \ \ \ \eta_i = \sum_k T^k_{ki}, \ \ \ \ \ \partial (\omega^{n-1}) = - \eta \wedge \omega^{n-1}.
\end{equation*}
In particular, $g$ is balanced if and only if $\eta =0$. Note also that $|\eta|^2_g\leq n|T|^2_g$ by the Cauchy-Schwarz inequality. We will use indices after comma to denote covariant derivatives with respect to $\nabla$. For instance, $T^j_{ik,\overline{\ell}}$ are the components of $\nabla_{\overline{e}_{\ell}}T$.

When we need to take derivatives, we will use local holomorphic coordinates $(z_1, \ldots , z_n)$. We write $\partial_i=\frac{\partial}{\partial z_i}$, $\partial_{\overline{j}} = \frac{\partial}{\partial \overline{z}_j}$, and
$$ \omega = \sqrt{-1} \sum_{i,j} g_{i\overline{j}} \,dz_i\wedge d\overline{z}_j , \ \ \ \ \ \sum_{j} g^{i\overline{j}} g_{k\overline{j}} = \delta_{ik}. $$
So as matrices we have $(g^{i\overline{j}}) = \,^t\!(g_{i\overline{j}})^{-1}$. In such coordinates it is convenient to lower the upper index of the torsion, and write
\begin{equation} \label{Tlower}
T_{ik\overline{\ell}} = \sum_j T^j_{ik}\, g_{j\overline{\ell}} = \partial_i g_{k\overline{\ell}} - \partial_k g_{i\overline{\ell}} , \ \ \ \ \ \ \eta_i = \sum_{k,\ell} g^{k\overline{\ell}} \,T_{ki\overline{\ell}} .
\end{equation}

More generally, we will use the same letter $k$ for a Hermitian tensor $k=(k_{i\overline{j}})$ and for its associated real $(1,1)$-form $\sqrt{-1}\sum k_{i\overline{j}}dz_i\wedge d\overline{z}_j$. Write $\tr_g k = \sum g^{i\overline{j}}k_{i\overline{j}}$. For $(1,0)$-forms $\alpha$, $\beta$ and a function $f$, we write
$$ (\alpha , \beta )_g = \re \sum_{i,j} g^{i\overline{j}} \alpha_i \overline{\beta_j}, \ \ \ \ \ |\alpha|^2_g = (\alpha , \alpha)_g, \ \ \ \ \ \Delta_g f = \sum_{i,j} g^{i\overline{j}} \partial_i \partial_{\overline{j}} f. $$

The next lemma collects the consequences of the pluriclosedness that we will need. The first part of it is formula (1) of \cite{GZ}, while the last equality in (\ref{etatrace}) is (2.3) of \cite{LiZ}.

\begin{lemma}[\cite{GZ, LiZ}] \label{lemma1}
Let $(M^n,g)$ be a Hermitian manifold. Then $g$ is pluriclosed if and only if under any local unitary frame it holds that
\begin{equation} \label{SKT}
\sum_{r} T^r_{ik} \overline{T^r_{j\ell }} \, = \, R_{i\overline{j}k\overline{\ell}} - R_{k\overline{j}i\overline{\ell}} + R_{k\overline{\ell}i\overline{j}} - R_{i\overline{\ell}k\overline{j}} \, = \, T^j_{ik,\overline{\ell}} - T^{\ell}_{ik,\overline{j}}
\end{equation}
for any $1\leq i,j,k,\ell \leq n$. In this case, we have
\begin{equation} \label{etatrace}
\sum_i \eta_{i,\overline{i}} = \frac{1}{2} |T|^2_g, \ \ \ \ \ \mbox{or equivalently,} \ \ \ \ \sum_{i,j} g^{i\overline{j}} \,\partial_{\overline{j}} \eta_i = \frac{1}{2}|T|^2_g .
\end{equation}
In particular, if a metric is both balanced and pluriclosed, then it is K\"ahler.
\end{lemma}

Since these are known results, we omit the proof here. Note that the second equality in (\ref{SKT}) is a consequence of the first Bianchi identity
\begin{equation} \label{Bianchi}
T^{\ell}_{ik,\overline{j}} = R_{k\overline{j}i\overline{\ell}} - R_{i\overline{j}k\overline{\ell}} ,
\end{equation}
which holds for any Hermitian metric, while (\ref{etatrace}) follows from (\ref{SKT}) by letting $j=i$ and $\ell =k$ and summing over $i$ and $k$. When $g$ is also balanced, we have $\eta =0$, hence $T=0$ by (\ref{etatrace}).

Next, let $\mu$ be a smooth positive volume form on $M^n$. Given a Hermitian metric $g$ on $M^n$, we will write
\begin{equation*}
F = \log \frac{\omega_g^n}{\mu}.
\end{equation*}
By the definition of $\eta$ we have $\partial (e^{-F}\omega_g^{n-1}) = - (\eta +\partial F) \wedge e^{-F}\omega_g^{n-1}$. So the $(1,0)$-form $\eta +\partial F$ measures how far $e^{-F}\omega_g^{n-1}$ is from being closed. It appears whenever we integrate by parts with respect to $\mu$:

\begin{lemma} \label{lemma2}
Let $g$ be a Hermitian metric and $\mu$ be a smooth positive volume form on $M^n$. In local holomorphic coordinates, denote the density of $\mu$ by the same letter. Then
\begin{equation*}
\sum_i \partial_i (\mu \,g^{i\overline{j}}) = - \mu \sum_i g^{i\overline{j}} (\eta_i +\partial_iF) , \ \ \ \ \ 1\leq j\leq n.
\end{equation*}
Therefore, when $M^n$ is compact, for any smooth $(1,0)$-form $\alpha$ and any smooth real functions $f_1$, $f_2$ on $M^n$ it holds that
\begin{eqnarray}
&& \int_M \re \Big( \sum_{i,j} g^{i\overline{j}} \partial_{\overline{j}}\alpha_i \Big) \mu \, = \, \int_M (\alpha , \eta +\partial F)_g \,\mu , \label{parts1} \\
&& \int_M f_1 \Delta_gf_2 \,\mu \, = \, - \int_M (\partial f_1, \partial f_2)_g \,\mu + \int_M f_1 (\partial f_2, \eta +\partial F)_g \, \mu . \label{parts2}
\end{eqnarray}
\end{lemma}

\begin{proof}
By the definition of the torsion and $\eta$, we have
\begin{eqnarray*}
\sum_i \partial_i g^{i\overline{j}} & = & - \sum_{i,k,\ell } g^{k\overline{j}} g^{i\overline{\ell}} \,\partial_i g_{k\overline{\ell}} \ = \ - \sum_{i,k,\ell } g^{k\overline{j}} g^{i\overline{\ell}} \,( \partial_k g_{i\overline{\ell}} + T_{ik\overline{\ell}}) \\
& = & - \sum_{k} g^{k\overline{j}} \,( \partial_k \log \det (g) + \eta_k ).
\end{eqnarray*}
Since $\partial \log \mu = \partial \log \det (g) - \partial F$, this gives us the first equality in the lemma. The other two follow from it or its conjugation by integration by parts.
\end{proof}

When $g=h$ is balanced and $\mu =\omega_h^n$, we have $F=0$ and $\eta =0$. So in this case (\ref{parts2}) simply says that the operator $\Delta_h$ is self-adjoint with respect to $\omega_h^n$.

Finally, let us return to our fixed metrics $h$, $g_0$ and the set ${\mathcal H}$. Clearly ${\mathcal H}$ is convex. Let $a$ be a real $1$-form. Since the $(2,0)$ and $(0,2)$ parts of $da$ have zero product with $\omega_h^{n-1}$, we have $(da)^{1,1}\wedge \omega_h^{n-1} = d(a\wedge \omega_h^{n-1})$. Thus by Stokes' theorem we get
\begin{equation} \label{mass}
\int_M \omega_g \wedge \omega_h^{n-1} = \int_M \omega_0 \wedge \omega_h^{n-1} , \ \ \ \ \ \mbox{or equivalently,} \ \ \ \ \int_M (\tr_hg) \,\omega_h^n = 1
\end{equation}
for any $g\in {\mathcal H}$, where in the second equality we used (\ref{normal}). This is how the balanced metric $h$ enters into our discussion. It is also the only bound that we have for all $g\in {\mathcal H}$ at this stage.

We fix some notation for the rest of the article. A smooth positive volume form $\mu$ with $\int_M\mu =1$ will be written as $\mu =w\,\omega_h^n$, where $w$ is a smooth positive function, called the {\em density} of $\mu$. For $g\in {\mathcal H}$, besides the function $F=\log (\omega_g^n/\mu )$, we will often use the following three functions:
\begin{equation*}
S=1+\tr_hg, \ \ \ \ \ \ r=\log S, \ \ \ \ \ \ v=\frac{w}{S}.
\end{equation*}
Note that $S\geq 1$, $r\geq 0$, and $\int_M S\,\omega_h^n=2$ by (\ref{normal}) and (\ref{mass}). We will use $C$ to denote positive constants which may change from line to line, and will specify their dependence when needed. For instance, $C_w$ means a constant which may depend on $w$ and its derivatives.

\vspace{0.3cm}

\section{The dual measure}\label{sec3}

In this section we fix a smooth positive volume form $\mu=w\,\omega_h^n$ with $\int_M\mu =1$, and study the maximizing sequences of $E_{\mu}$, namely, sequences $\{ g_j\} \subseteq {\mathcal H}$ with $E_{\mu}(g_j) \rightarrow \sup E_{\mu}$.

First of all, $\sup E_{\mu}$ is finite. To see this, take a Hermitian metric $\tilde{h}$ on $M^n$ with $\omega_{\tilde{h}}^n=\mu$. By the arithmetic-geometric mean inequality, Jensen's inequality, and (\ref{mass}), for any $g\in {\mathcal H}$ we have
\begin{equation} \label{Ebound}
E_{\mu}(g) = \int_M \log \frac{\omega_g^n}{\omega_{\tilde{h}}^n} \,\mu \ \leq \ n\log \Big( \frac{1}{n} \int_M (\tr_{\tilde{h}}g )\,\mu \Big) \ \leq \ C_w .
\end{equation}

Next, in order to measure the difference between two metrics $\hat{g}$ and $g$ at a given point, we introduce the quantity
\begin{equation} \label{defect}
D(\hat{g}, g) = \tr_{\hat{g}}g - \log \frac{\omega_g^n}{\omega_{\hat{g}}^n} - n = \sum_{i=1}^n (x_i -1-\log x_i ),
\end{equation}
where $x_1, \ldots ,x_n$ are the eigenvalues of $g$ with respect to $\hat{g}$. Since $x-1-\log x \geq 0$ for any $x>0$, with equality only at $x=1$, we have $D(\hat{g},g)\geq 0$, and $D(\hat{g},g)=0$ if and only if $\hat{g}=g$ at the point.

Let ${\mathcal T}$ be the space of all continuous Hermitian tensors $k$ on $M^n$, equipped with the supremum norm. A {\em positive functional} ${\mathcal B}$ on ${\mathcal T}$ is a linear functional with ${\mathcal B}(k)\geq 0$ whenever $k\geq 0$. By the Riesz representation theorem, such a ${\mathcal B}$ is given by a positive measure with values in Hermitian matrices. In particular, for any Borel subset $U\subseteq M$, we can restrict the measure on $U$, and we will denote by $\int_U {\mathcal B}(k)$ the value at $k$ of the resulting functional. The main result of this section is the following:

\begin{lemma} \label{lemma3}
Let $\mu$ be a smooth positive volume form on $M^n$ with $\int_M\mu =1$. Then there exist a positive functional ${\mathcal B}$ on ${\mathcal T}$ and a measurable Hermitian metric $\hat{g}$, which is defined and positive definite almost everywhere, such that the following hold:
\begin{enumerate}
\item ${\mathcal B}\big( (da)^{1,1}\big) =0$ for any smooth real $1$-form $a$, and ${\mathcal B}(g_0)=n$. In particular, ${\mathcal B}(g)=n$ for any $g\in {\mathcal H}$.
\item For any $k\in {\mathcal T}$, it holds that
\begin{equation} \label{Lebesgue}
{\mathcal B}(k) = \int_M (\tr_{\hat{g}}k) \,\mu + {\mathcal B}_s(k),
\end{equation}
where ${\mathcal B}_s$ is a positive functional whose measure is concentrated on a set of $\mu$-measure zero.
\item For any $g\in {\mathcal H}$, it holds that
\begin{equation} \label{duality}
\sup E_{\mu}- E_{\mu}(g) = \int_M D(\hat{g},g)\, \mu + {\mathcal B}_s(g).
\end{equation}
\item Any maximizing sequence of $E_{\mu}$ converges to $\hat{g}$ in measure. Also, $\int_M (\tr_h\hat{g})\,\omega_h^n\leq 1$.
\item For any $g\in {\mathcal H}$, the inequality $g\geq \frac{1}{2}\hat{g}$ holds outside of a set whose $\mu$-measure is at most $6\,(\sup E_{\mu}-E_{\mu}(g))$. In particular, $\,\tr_{g}g_0 \leq 2\, \tr_{\hat{g}}g_0$ outside of this set.
\end{enumerate}
\end{lemma}

We will call ${\mathcal B}$ the {\em dual measure}, and ${\mathcal B}_s$ its {\em singular part}. Part (i) says that the positive $(n-1,n-1)$-current associated with ${\mathcal B}$ is closed. Note that at this stage we do not know that each of the two terms on the right hand side of (\ref{Lebesgue}) vanishes on $(da)^{1,1}$. This issue will be addressed in \S \ref{sec5}.

\begin{proof}
{\em Step 1: construction of ${\mathcal B}$.} Use (\ref{functional}) to define $E_{\mu}(k)$ for any positive definite $k\in {\mathcal T}$, and let
$$ I(k) = \sup \{ E_{\mu}(k+(da)^{1,1}) \mid a \ \mbox{is a smooth real $1$-form with} \ k+(da)^{1,1}>0 \} . $$
Here the domain of $I$ consists of all $k\in {\mathcal T}$ for which there is at least one such $a$. It is open, as any $a$ which works for $k$ also works for tensors sufficiently close to $k$. Since $\log \det$ is concave on positive definite matrices, by taking convex combinations of $(k,a)$ we see that the domain of $I$ is convex and $I$ is concave. The argument in (\ref{Ebound}) applies to $k+(da)^{1,1}$ as well and gives a local upper bound for $I$, while any fixed $a$ gives a local lower bound. Therefore $I$ is continuous.

Note that $I(g_0)=\sup E_{\mu}$. Since $g_0$ is an interior point in the domain of $I$, by the Hahn-Banach theorem the graph of $I$ has a supporting hyperplane at $g_0$, namely, there exists a continuous linear functional ${\mathcal B}$ on ${\mathcal T}$ such that
\begin{equation} \label{support}
I(k) \leq {\mathcal B}(k-g_0) + \sup E_{\mu}
\end{equation}
for any $k$ in the domain of $I$. If $k_0\geq 0$, then $I(g_0+tk_0)\geq I(g_0)$ for $t>0$ since $\log \det$ is monotone, so ${\mathcal B}(k_0)\geq 0$ and ${\mathcal B}$ is positive. Since $I(g_0+t(da)^{1,1})=I(g_0)$ for $|t|$ small, we have ${\mathcal B}((da)^{1,1})=0$. Finally, since $I(tg_0)=n\log t+\sup E_{\mu}$ for $t>0$, differentiating at $t=1$ gives us ${\mathcal B}(g_0)=n$. This proves part (i).

\vsv

{\em Step 2: the absolutely continuous part.} From (\ref{support}) and $E_{\mu}(k)\leq I(k)$ we get $E_{\mu}(k)-{\mathcal B}(k)\leq \sup E_{\mu}-n$ for any positive definite $k\in {\mathcal T}$. Letting $k$ go through a maximizing sequence in ${\mathcal H}$ we see that
\begin{equation} \label{Legendre}
\sup \, \{ E_{\mu}(k) - {\mathcal B}(k) \mid k \in {\mathcal T}, \ k>0 \} = \sup E_{\mu}-n.
\end{equation}
Let us compute the left hand side directly. Use frames which are unitary with respect to the metric $\tilde{h}$ in (\ref{Ebound}). Then $E_{\mu}(k)=\int_M \log \det (k)\,\mu$. Write the Lebesgue decomposition of ${\mathcal B}$ with respect to $\mu$ as
$$ {\mathcal B}(k) = \int_M \tr(bk) \, \mu + {\mathcal B}_s(k), $$
where $b\geq 0$ is a Hermitian matrix with $L^1$ entries. We claim that
\begin{equation} \label{Legendre2}
\sup \, \{ E_{\mu}(k) - {\mathcal B}(k) \mid k \in {\mathcal T}, \ k>0 \} = \int_M \big( - \log \det (b) - n \big) \mu .
\end{equation}
We first restrict ourselves to those $k$ with $\frac{1}{N}I\leq k \leq NI$, where $N\geq 1$ is an integer. The supremum will not change if we allow measurable $k$ in this range. This is because any such $k$ can be approximated in $L^1$, with respect to the measure $\mu + \tr({\mathcal B})$, by continuous tensors, and the latter can be projected back to the range by truncating their eigenvalues, while $\log \det$ is Lipschitz in this range. Now on the set of $\mu$-measure zero where ${\mathcal B}_s$ is concentrated, we take $k=\frac{1}{N}I$, whose contribution is $-\frac{1}{N} {\mathcal B}_s(\tilde{h})$ and goes to $0$ as $N\rightarrow \infty$. On the complement, we maximize $\log \det (k)- \tr(bk)$ at each point. By Hadamard's inequality, we may assume that $k$ is diagonal in the basis which diagonalizes $b$, so we are reduced to maximizing $\log t -\lambda t$ for $\frac{1}{N}\leq t\leq N$, where $\lambda \geq 0$ is an eigenvalue of $b$. The maximum is attained when $t$ is the point in $[\frac{1}{N},N]$ closest to $\frac{1}{\lambda}$ (which is $t=N$ when $\lambda =0$). Thus the maximizing matrix is a continuous function of $b$ by the spectral calculus, hence is measurable. When $N=1$ the maximum at the point is $-\tr(b)$, and it increases to $-\log \det (b) -n$ as $N\rightarrow \infty$. Since $\tr(b)$ is integrable, (\ref{Legendre2}) follows from the monotone convergence theorem.

By (\ref{Legendre}) and (\ref{Legendre2}) we get
\begin{equation} \label{mformula}
\sup E_{\mu} = - \int_M \log \det (b)\,\mu .
\end{equation}
In particular $\log \det (b)$ is integrable, so $b$ is positive definite almost everywhere. Let $\hat{g}$ be the metric whose matrix is $b^{-1}$. Then $\tr(bk)=\tr_{\hat{g}}k$ and we have proved (\ref{Lebesgue}). Note that $\hat{g}$ is independent of the choice of the frames.

\vsv

{\em Step 3: the remaining parts.} Let $g\in {\mathcal H}$. By part (i) and (\ref{Lebesgue}) we have $n=\int_M (\tr_{\hat{g}}g)\,\mu +{\mathcal B}_s(g)$. Combining this with (\ref{mformula}), we get
$$ \sup E_{\mu}-E_{\mu}(g) = \int_M \Big( -\log \frac{\omega_g^n}{\omega_{\hat{g}}^n} \Big) \mu = \int_M \Big( \tr_{\hat{g}}g -\log \frac{\omega_g^n}{\omega_{\hat{g}}^n} - n \Big) \mu + {\mathcal B}_s(g), $$
which is (\ref{duality}). If $g_j$ is a maximizing sequence, then $\int_M D(\hat{g},g_j)\mu \rightarrow 0$. Since the function $x-1-\log x$ is positive away from $1$ and goes to infinity when $x\rightarrow 0$ or $x\rightarrow \infty$, the eigenvalues of $g_j$ with respect to $\hat{g}$ all converge to $1$ in measure. As $\hat{g}$ is finite almost everywhere, this means that $g_j$ converges to $\hat{g}$ in measure. Now a subsequence of $g_j$ converges to $\hat{g}$ almost everywhere, so by Fatou's lemma and (\ref{mass}) we get $\int_M (\tr_h\hat{g})\,\omega_h^n \leq 1$, and part (iv) is proved.

To prove part (v), note that at any point where $g\geq \frac{1}{2}\hat{g}$ fails, at least one of the eigenvalues $x_i$ is less than $\frac{1}{2}$, so $D(\hat{g},g)\geq \frac{1}{2}-1-\log \frac{1}{2}=\log 2-\frac{1}{2} >\frac{1}{6}$. Hence by (\ref{duality}), the $\mu$-measure of the set of such points is at most $6\,(\sup E_{\mu}-E_{\mu}(g))$. This completes the proof of the lemma.
\end{proof}

\vspace{0.3cm}

\section{A twisted pluriclosed flow}\label{sec4}

In this section we study a flow which stays in ${\mathcal H}$. It will be used twice. In \S \ref{sec5} and \S \ref{sec6} it is used to show that the singular part of the dual measure vanishes, and to prove part (i) of Theorem \ref{thm2}. In \S \ref{sec7} and \S \ref{sec8} we will need a perturbation of it by a small parameter $\epsilon$. We will treat the two equations together here.

\subsection{The equation and the main estimate}

Let $\mu=w\,\omega_h^n$ be a smooth positive volume form with $\int_M\mu=1$. For $g\in {\mathcal H}$, let $T$, $\eta$, $F$, $S$ and $r$ be as in \S \ref{sec2}. In addition to $\eta$, we will also need the contraction of the torsion of $g$ with the metric $h$. We write
\begin{equation*}
\eta_i = \sum_{k,\ell} g^{k\overline{\ell}} \,T_{ki\overline{\ell}} , \ \ \ \ \ \tilde{\eta}_i = \sum_{k,\ell} h^{k\overline{\ell}} \,T_{ki\overline{\ell}}.
\end{equation*}
We emphasize that in the definition of $\tilde{\eta}$ the torsion $T$ is that of $g$, not of $h$. Fix a constant $0<\kappa <\frac{1}{2}$, whose value will be specified in \S \ref{sec9}, and introduce the functions
\begin{equation} \label{psi}
\psi (r) = 1-\frac{\kappa }{1+r}, \ \ \ \ \ c(S)=\frac{\psi (\log S)}{S}, \ \ \ \ \ \Phi (S) = \int_1^S c(s)ds .
\end{equation}
Here are the properties that we will need. We have $\frac{1}{2}\leq \psi \leq 1$ and $\psi'(r)= \frac{\kappa}{(1+r)^2} \leq \psi (r)$ for $r\geq 0$. Therefore
\begin{equation*}
0<c(S)\leq \frac{1}{S}, \ \ \ \ \ 0\leq -\frac{c'(S)}{c(S)} = \frac{1}{S}\Big( 1- \frac{\psi'(r)}{\psi (r)} \Big) \leq \frac{1}{S}.
\end{equation*}
Note also that although $\psi$ is bounded, the integral of $\sqrt{\psi'}$ on $[0,r]$ is $\sqrt{\kappa}\log (1+r)$, which goes to infinity as $r\rightarrow \infty$. This will be used in \S \ref{sec10}.

Let $0\leq \epsilon \leq 1$ be a constant. We consider the evolution equation
\begin{equation} \label{flow}
\frac{\partial}{\partial t} \omega_g \, = \, \sqrt{-1} \big( \partial \,\overline{\eta_{\epsilon}} - \dbar \eta_{\epsilon} \big) + \ddbar f_{\epsilon}, \ \ \ \ \ \eta_{\epsilon} = \eta + \epsilon c(S) \tilde{\eta}, \ \ \ f_{\epsilon } = F+ \epsilon \Phi (S),
\end{equation}
where $w$ does not depend on $t$. In local holomorphic coordinates, it is
\begin{equation} \label{flowcoord}
\frac{\partial}{\partial t} g_{i\overline{j}} = \partial_{\overline{j}} (\eta_{\epsilon})_i + \partial_i \overline{(\eta_{\epsilon})_j} + \partial_i \partial_{\overline{j}} f_{\epsilon}.
\end{equation}
Here $\overline{\eta_{\epsilon}}$ is the conjugate of $\eta_{\epsilon}$. The right hand side of (\ref{flow}) is equal to $(da)^{1,1}$ for the real $1$-form
\begin{equation} \label{primitive}
a = \sqrt{-1} \,( \overline{\eta_{\epsilon}} - \eta_{\epsilon} ) + \frac{\sqrt{-1}}{2} ( \dbar - \partial ) f_{\epsilon} .
\end{equation}
So any smooth positive solution with initial metric in ${\mathcal H}$ will stay in ${\mathcal H}$.

Let us compare (\ref{flow}) with the pluriclosed flow of Streets and Tian \cite{ST}. Denote by $\Psi$ the Chern-Ricci form of $\mu$, given in local holomorphic coordinates by $\Psi=-\ddbar\log\mu$. In our notation the standard pluriclosed flow is
\begin{equation*}
\frac{\partial}{\partial t}\omega_g
=\sqrt{-1}\big(\partial\overline{\eta}-\dbar\eta\big)+\ddbar F-\Psi .
\end{equation*}
Here $\ddbar F-\Psi=\ddbar\log\det(g)$ is independent of $\mu$. By (\ref{primitive}) with $\epsilon=0$, the Aeppli class along the standard flow satisfies
\begin{equation*}
[\omega_{g(t)}]_A=[\omega_{g(0)}]_A-t[\Psi]_A
\end{equation*}
(see Streets and Tian \cite[\S 5]{STreg} and Streets \cite[\S 3.2]{Ssurvey}). Adding $\Psi$ to the standard flow gives (\ref{flow}) with $\epsilon=0$ and keeps the class fixed. We will see in Lemma~\ref{lemma13} that this same choice gives (\ref{introvariation}).

By the identity for the second Chern-Ricci curvature in \S\ref{secRicci}, we can also write (\ref{flowcoord}) with $\epsilon=0$ in the form
\begin{equation*}
\frac{\partial}{\partial t}g_{i\overline{j}}
= -Ric^{(2)}_{i\overline{j}} + A_{i\overline{j}} + \Psi_{i\overline{j}},
\qquad \Psi_{i\overline{j}}=-\partial_i\partial_{\overline{j}}\log\mu .
\end{equation*}
Omitting $\Psi_{i\overline{j}}$ gives the original equation of Streets and Tian \cite[(1.3)]{ST}. For K\"ahler initial data the twisted flow with $\epsilon=0$ reduces to the flow considered by Cao \cite{Cao} for prescribing the Ricci form.

The perturbation for $\epsilon>0$ has a different purpose. Since $\partial\Phi(S)=\psi(r)\partial r$, the term $\epsilon\Phi(S)$ in $f_{\epsilon}$ gives rise to the last term in (\ref{pert}) below. We perturb $\eta$ at the same time so that the second order terms still combine to give a scalar principal part on pluriclosed metrics, as we shall see in the proof of Lemma~\ref{lemma4}.

Let us write
\begin{equation*}
\gamma^{k\overline{\ell}} = g^{k\overline{\ell}} + \epsilon c(S) h^{k\overline{\ell}}, \ \ \ \ \ {\mathcal L} = \frac{\partial}{\partial t} - \sum_{k,\ell} \gamma^{k\overline{\ell}} \partial_k \partial_{\overline{\ell}} .
\end{equation*}
On functions we have ${\mathcal L}=\frac{\partial}{\partial t} - \Delta_g - \epsilon c(S)\Delta_h$. The main result of this section is the following:

\begin{proposition} \label{prop1}
For each fixed $w$, there are positive constants $a_w$ and $C_w$, which are independent of $\epsilon \in [0,1]$ and the initial metric, such that the following hold. Let $0<\delta \leq 1$, and let $g(0)\in {\mathcal H}$ satisfy $g(0)\geq \delta g_0$. Then (\ref{flow}) has a smooth positive solution $g(t)$ for $t\in [0,a_w\delta ]$, and on this interval we have
\begin{equation} \label{Qbound}
\tr_gg_0 \leq \frac{2n}{\delta } , \ \ \ \ \ \ {\mathcal L}(\tr_gg_0) \leq C_w (\tr_gg_0)^2.
\end{equation}
Moreover, when $\epsilon =0$, if $f$ is a solution to the heat equation $\frac{\partial}{\partial t}f=\Delta_gf$ on $[0,a_w\delta ]$ with $0<f(0)\leq A$ for some constant $A$, then $0<f\leq A$ and
\begin{equation} \label{Hamilton}
t\,|\partial \log f|_g^2 \leq C_w \log \frac{A}{f}.
\end{equation}
\end{proposition}

For fixed $w$, both the time $a_w\delta$ and the bound in (\ref{Qbound}) depend on $g(0)$ only through $\delta$. The higher order estimates used to continue an individual solution may depend on the initial metric. The estimate (\ref{Hamilton}), needed only when $\epsilon=0$, is of the same form as Hamilton's gradient estimate for the heat equation on a fixed Riemannian manifold \cite[Theorem~1.1]{Ham}.

For $\epsilon>0$ the principal part of (\ref{flow}) changes. We now prove the estimates in Proposition~\ref{prop1}.

\subsection{Short-time existence}

\begin{lemma} \label{lemma4}
For any smooth $g(0)\in {\mathcal H}$, the equation (\ref{flow}) has a unique smooth positive solution on a short time interval.
\end{lemma}

\begin{proof}
For a Hermitian metric $g$, let
\begin{equation*}
U_{ki\overline{\ell}\overline{j}} = \partial_{\overline{\ell}} T_{ki\overline{j}} - \partial_{\overline{j}} T_{ki\overline{\ell}} .
\end{equation*}
By (\ref{Tlower}), $g$ is pluriclosed if and only if $U=0$. Using (\ref{Tlower}) again, we see that the terms involving second order derivatives of $g$ on the right hand side of (\ref{flowcoord}) are
\begin{equation} \label{leading}
\sum_{k,\ell} \gamma^{k\overline{\ell}} \big( \partial_k \partial_{\overline{j}} g_{i\overline{\ell}} + \partial_i \partial_{\overline{\ell}} g_{k\overline{j}} - \partial_i \partial_{\overline{j}} g_{k\overline{\ell}} \big) \, = \, \sum_{k,\ell} \gamma^{k\overline{\ell}} \big( \partial_k \partial_{\overline{\ell}} g_{i\overline{j}} - U_{ki\overline{\ell}\overline{j}} \big) .
\end{equation}
Here we used the fact that $\Phi'=c$, so the Hessians of $F$ and $\epsilon \Phi (S)$ give us exactly the coefficient $\gamma^{k\overline{\ell}}$. Now consider the equation obtained by adding $\sum \gamma^{k\overline{\ell}}U_{ki\overline{\ell}\overline{j}}$ to the right hand side of (\ref{flowcoord}). It has leading term $\sum \gamma^{k\overline{\ell}} \partial_k \partial_{\overline{\ell}} g_{i\overline{j}}$, so it is a strongly parabolic system on the bundle of Hermitian tensors, and by \cite[Theorem 1.1]{Huang} it has a unique smooth solution on a short time interval with the given initial value.

We claim that $U=0$ holds for this solution, so it is actually a solution to (\ref{flow}). To see this, apply the operator which defines $U$ to the equation. The right hand side of (\ref{flowcoord}) is in the form $(da)^{1,1}$, thus contributes zero. For the added term, from (\ref{Tlower}) and the definition of $U$ we have
\begin{eqnarray*}
&& \partial_k U_{pi\overline{\ell}\overline{j}} - \partial_i U_{pk\overline{\ell}\overline{j}} \ = \ \partial_p U_{ki\overline{\ell}\overline{j}} , \\
&& \partial_{\overline{\ell}} U_{ki\overline{q}\overline{j}} - \partial_{\overline{j}} U_{ki\overline{q}\overline{\ell}} \ = \ \partial_{\overline{q}} U_{ki\overline{\ell}\overline{j}} .
\end{eqnarray*}
So the terms with two derivatives on $U$ add up to $\sum_{p,q} \gamma^{p\overline{q}} \partial_p \partial_{\overline{q}} U_{ki\overline{\ell}\overline{j}}$, while the other terms are linear in $U$ and its first order derivatives. Namely, $U$ satisfies a homogeneous linear parabolic system with smooth coefficients. Since $U=0$ at $t=0$, we get $U=0$. Conversely, any solution to (\ref{flow}) with initial metric in ${\mathcal H}$ satisfies $U=0$, thus is a solution to the new system, and the uniqueness follows.
\end{proof}

\subsection{The generalized metric}

We now describe the generalized metric in our notation. Cover $M^n$ by finitely many coordinate balls, each contained in a slightly larger one. Since $\partial \dbar \omega_0=0$, for each fixed $i,k$ the $(0,1)$-form $\sum_{\ell} T_{ik\overline{\ell}}(g_0)d\overline{z}_{\ell}$ is $\dbar$-closed. So by the $\dbar$-Poincar\'e lemma, on each of the larger balls there exists a skew-symmetric matrix $B^0=(B^0_{ik})$ of smooth functions, such that $\partial_{\overline{\ell}} B^0_{ik} = T_{ik\overline{\ell}}(g_0)$. We fix these balls and the matrices $B^0$ once for all, and will make our estimates on the smaller balls.

Let $g(t)$ be a solution to (\ref{flow}), with $\omega_{g(0)}=\omega_0+(da)^{1,1}$ where $a^{1,0}=\sum_i a_idz_i$. Let $B=(B_{ik})$ be the skew-symmetric matrix determined by
\begin{equation} \label{Bflow}
B_{ik}(0) = B^0_{ik} + \sqrt{-1} \,(\partial_i a_k - \partial_k a_i), \ \ \ \ \ \frac{\partial }{\partial t} B_{ik} = \partial_i (\eta_{\epsilon})_k - \partial_k (\eta_{\epsilon})_i .
\end{equation}
It is easy to check from (\ref{Tlower}) and (\ref{flowcoord}) that
\begin{equation} \label{Bfield}
\partial_{\overline{\ell}} B_{ik} = T_{ik\overline{\ell}}
\end{equation}
for all $t$, where the right hand side is for the metric $g(t)$. Thus $B$ plays the role of the torsion potential in Streets \cite[\S 4]{Streets} (see also \cite{JS}). At each point, we consider the Hermitian form $G$ on ${\mathbb C}^{2n}$ given by
\begin{equation} \label{Gform}
G[x,y] = \sum_{i,j} g_{i\overline{j}} \,x_i\overline{x}_j + \sum_{i,j} g^{i\overline{j}} s_i\overline{s}_j , \ \ \ \ \ s_j = y_j + \sum_i x_i B_{ij} ,
\end{equation}
where $x,y\in {\mathbb C}^n$ are column vectors. Here we think of $x$ as a $(1,0)$ tangent vector and $y$ as a $(1,0)$ covector. So $G$ measures the length of $x$ by $g$, and the length of $y$, shifted by $B$, by the inverse of $g$. The matrix of $G$ is
\begin{equation*}
G = \left[ \begin{array}{cc} I & B \\ 0 & I \end{array} \right] \left[ \begin{array}{cc} g & 0 \\ 0 & \,^t\!g^{-1} \end{array} \right] \left[ \begin{array}{cc} I & 0 \\ B^{\ast} & I \end{array} \right] , \ \ \ \ \ \det (G)=1,
\end{equation*}
where $B^{\ast}$ is the conjugate transpose of $B$. We will call $G$ the {\em generalized metric} of $g$. The matrix $G$ has the same block form as the matrix $W$ of Streets \cite[Definition~5.2 and Lemma~5.4]{Streets}. See also \cite[(1.2)]{JS}.

We remark that $G$ is well-defined on a holomorphic vector bundle of rank $2n$ which does not depend on $t$. To see this, let $J$ be the Jacobian matrix of a change of coordinates, so that $g$ becomes $g'=\,^t\!Jg\overline{J}$. Then $B$ becomes $B'=\,^t\!JBJ+\Gamma$, where $\Gamma$ is a skew-symmetric matrix of holomorphic functions which is determined by the choices of $B^0$ only. If we transform $x$ and $y$ by
$$ x'=J^{-1}x, \ \ \ \ y' = \,^t\!Jy - \,^t\Gamma x', $$
then $y'+\,^t\!B'x' = \,^t\!J(y+\,^t\!Bx)$, so the value of (\ref{Gform}) is unchanged, and the transition matrices are holomorphic with determinant $1$.

For the bundle construction and the formulation of the pluriclosed flow in terms of a Hermitian metric on a fixed holomorphic Courant algebroid, see \cite[\S\S 3 and 5]{GJS}. We will apply ${\mathcal L}$ to the entries of $G$ in each of the fixed coordinate balls.

For the standard pluriclosed flow, Streets \cite[Propositions~5.11 and 5.13]{Streets} showed that the corresponding matrix $W$ satisfies $(\partial_t-\Delta_g)W\leq 0$ in local holomorphic coordinates. For (\ref{flow}), it is important to retain a negative term involving the first derivatives of $G$, with a coefficient independent of $\epsilon$.

\begin{lemma} \label{lemma5}
In each of the fixed coordinate balls it holds that
\begin{equation} \label{Gineq}
{\mathcal L}G \, \leq \, - \frac{1}{2} \sum_{k,\ell} g^{k\overline{\ell}} (\partial_k G)\, G^{-1} (\partial_{\overline{\ell}} G) + C_w (\tr_gg_0)\, G ,
\end{equation}
where the constant $C_w$ is independent of $\epsilon \in [0,1]$ and the initial metric.
\end{lemma}

\begin{proof}
The proof is a direct, though somewhat long, computation. We will divide it into five steps.

\vsv

{\em Step 1: normalization.} Fix a point and a time. Both sides of (\ref{Gineq}) transform in the same way under a constant linear change of $(z_1, \ldots ,z_n)$ and under a shift of $B$ by a constant skew-symmetric matrix. So we may assume that at the given point we have
\begin{equation} \label{normalization}
g_{i\overline{j}}=\delta_{ij}, \ \ \ \ \ h^{i\overline{j}} = \lambda_i\delta_{ij}, \ \ \ \ \ B=0, \ \ \ \ \ S=1+\sum_i \lambda_i.
\end{equation}
Here $\lambda_1, \ldots ,\lambda_n$ are the eigenvalues of $g$ with respect to $h$. We will write $X_{ki\overline{p}}=\partial_k g_{i\overline{p}}$, so $T_{ki\overline{p}} = X_{ki\overline{p}} - X_{ik\overline{p}}$.

Fix column vectors $x$, $y\in {\mathbb C}^n$, and let $z=\overline{y}$. We will use a vector at the place of a lower index to denote the contraction. For instance, $X_{kx\overline{p}}=\sum_i x_i X_{ki\overline{p}}$, $X_{kp\overline{z}} = \sum_i \overline{z}_i X_{kp\overline{i}}$, and $B_{xp}=\sum_i x_iB_{ip}$. Introduce the following three $n\times n$ matrices:
\begin{equation} \label{KNL}
K_{kp} = X_{kx\overline{p}} - \overline{T_{zp\overline{k}}} , \ \ \ \ \ N_{kp} = X_{kz\overline{p}} - \overline{T_{xp\overline{k}}} , \ \ \ \ \ L_{kp} = \partial_k B_{xp} - X_{kp\overline{z}} .
\end{equation}
For a matrix $W$, write $|W|^2=\sum_{k,p} |W_{kp}|^2$ and $|W|^2_{\lambda}=\sum_{k,p}\lambda_k |W_{kp}|^2$.

\vsv

{\em Step 2: the formula for ${\mathcal L}G$.} We claim that at the given point, for the constant vectors $x$, $y$ it holds that
\begin{eqnarray}
({\mathcal L}G)[x,y] & = & ({\mathcal L}g)_{x\overline{x}} - ({\mathcal L}g)_{z\overline{z}} + 2\re \, ({\mathcal L}B)_{xz} \nonumber \\
& & -\, |L|^2 - |N|^2 - \epsilon c\, ( |L|^2_{\lambda} + |N|^2_{\lambda} ) , \label{raw}\\
\sum_k \big( (\partial_k G)G^{-1}(\partial_{\overline{k}} G)\big) [x,y] & = & |K|^2 + |L|^2 . \label{raw2}
\end{eqnarray}
To see the first one, note that the first term in (\ref{Gform}) gives $({\mathcal L}g)_{x\overline{x}}$. For the second term, write it as $\,^t\!s\, (\,^t\!g^{-1})\, \overline{s}$ with $s=y+\,^t\!Bx$. At the given point we have
$$ {\mathcal L}(\,^t\!g^{-1}) = -\,^t({\mathcal L}g) - \sum_k (1+\epsilon c\lambda_k) \big( (\partial_k \,^t\!g)(\partial_{\overline{k}} \,^t\!g) + (\partial_{\overline{k}} \,^t\!g)(\partial_{k} \,^t\!g) \big) . $$
When we combine the quadratic terms here with the first order derivatives of $s$, the result is the negative of
$$ \sum_k (1+\epsilon c\lambda_k) \big( |\partial_k \!\,^t\!s - \,^t\!s \,\partial_k\!\,^t\!g |^2 + |\partial_{\overline{k}} \!\,^t\!s - \,^t\!s \,\partial_{\overline{k}}\!\,^t\!g |^2 \big) . $$
The $p$-th entry of the row vector in the first norm is $\partial_kB_{xp}- X_{kp\overline{z}}=L_{kp}$, while by (\ref{Bfield}) that of the second one is $\partial_{\overline{k}}B_{xp} - \overline{X_{kz\overline{p}}} = T_{xp\overline{k}} - \overline{X_{kz\overline{p}}} = -\overline{N_{kp}}$. This gives us (\ref{raw}). For (\ref{raw2}), since $B=0$ and $G=I$ at the point, we have
$$ \partial_k G = \left[ \begin{array}{cc} X_k & \partial_kB \\ (\partial_{\overline{k}}B)^{\ast} & - \,^t\!X_k \end{array} \right] , \ \ \ \ \ X_k = (X_{ki\overline{p}})_{1\leq i,p\leq n} . $$
Multiplying on the left by the row vector $(\,^t\!x, \,^t\!y)$ and using (\ref{Bfield}) again, we obtain the row vector with entries $K_{k1}, \ldots , K_{kn}$, $L_{k1}, \ldots , L_{kn}$. So (\ref{raw2}) holds.

By (\ref{raw2}), in order to prove the lemma, it suffices to show that the right hand side of (\ref{raw}) is bounded from above by $-\frac{1}{2}(|K|^2+|L|^2) + C_w(\tr_gg_0)(|x|^2+|y|^2)$.

\vsv

{\em Step 3: the case $\epsilon =0$.} Recall that $\Psi_{i\overline{j}} = -\partial_i\partial_{\overline{j}} \log \mu$. We claim that when $\epsilon =0$, at the given point it holds that
\begin{eqnarray}
({\mathcal L}g)_{i\overline{j}} & = & - \sum_{k,p} X_{ki\overline{p}} \overline{X_{kj\overline{p}}} + \sum_{k,p} T_{ik\overline{p}} \overline{T_{jk\overline{p}}} + \Psi_{i\overline{j}} , \label{Lg} \\
({\mathcal L}B)_{ij} & = & - \sum_{k,p} \big( X_{ki\overline{p}} T_{pj\overline{k}} + T_{ip\overline{k}} X_{kj\overline{p}} \big) . \label{LB}
\end{eqnarray}
Since $U=0$, by (\ref{leading}) all the second order derivatives of $g$ in ${\mathcal L}g$ cancel with each other. What is left is $\Psi_{i\overline{j}}$, together with the terms where a derivative falls on $g^{k\overline{\ell}}$ in (\ref{flowcoord}), which are
$$ - \sum_{k,p} \big( T_{ki\overline{p}}\overline{X_{jk\overline{p}}} + X_{ik\overline{p}}\overline{T_{kj\overline{p}}} + X_{ik\overline{p}} \overline{X_{jk\overline{p}}} \big) . $$
Replacing $X_{ik\overline{p}}$ by $X_{ki\overline{p}}+T_{ik\overline{p}}$ and $X_{jk\overline{p}}$ by $X_{kj\overline{p}}+T_{jk\overline{p}}$, we get (\ref{Lg}). Similarly, by (\ref{Bflow}) we have $\frac{\partial}{\partial t}B_{ij}=\partial_i\eta_j - \partial_j\eta_i$. By (\ref{Tlower}) we have $\partial_iT_{pj\overline{k}} - \partial_jT_{pi\overline{k}}=\partial_pT_{ij\overline{k}}$, whose trace is equal to $\sum_k \partial_k\partial_{\overline{k}}B_{ij}$ by (\ref{Bfield}). So the second order derivatives cancel again, and we are left with
$$ ({\mathcal L}B)_{ij} = - \sum_{k,p} \big( X_{ik\overline{p}} T_{pj\overline{k}} + T_{ip\overline{k}} X_{jk\overline{p}} \big) . $$
Make the same replacement as before. The extra term is $-\sum_{k,p} (T_{ik\overline{p}}T_{pj\overline{k}} + T_{ip\overline{k}}T_{jk\overline{p}})$, which is zero as we can switch $k$ and $p$ in the first product. So (\ref{LB}) is established. Substituting (\ref{Lg}) and (\ref{LB}) into (\ref{raw}) with $\epsilon =0$ and expanding $|N|^2$, we get
\begin{equation} \label{Gunperturbed}
({\mathcal L}G)[x,y] = - |K|^2 - |L|^2 + \Psi_{x\overline{x}} - \Psi_{z\overline{z}} .
\end{equation}

\vsv

{\em Step 4: the perturbation terms.} Now let $\epsilon >0$. Denote by $\epsilon c\,P^{(1)}_{i\overline{j}}$ and $\epsilon c\,P^{(2)}_{ij}$ the extra terms in $({\mathcal L}g)_{i\overline{j}}$ and $({\mathcal L}B)_{ij}$, respectively. Write
$$ \nu = - \frac{c'(S)}{c(S)} \in \big[ 0,\frac{1}{S}\big] , \ \ \ \ \ S_i=\partial_iS, \ \ \ \ \ b_i = \sum_p \partial_i h^{p\overline{p}} . $$
By the same cancellation of second order derivatives as in Step 3, we get
\begin{eqnarray*}
P^{(1)}_{i\overline{j}} & = & \sum_{k,p} \big( (\partial_{\overline{j}} h^{k\overline{p}}) X_{ki\overline{p}} + (\partial_i h^{p\overline{k}}) \overline{X_{kj\overline{p}}} \big) + \sum_p \partial_i\partial_{\overline{j}} h^{p\overline{p}} - \nu \big( S_i\overline{S_j} + \tilde{\eta}_i \overline{S_j} + S_i \overline{\tilde{\eta}_j} \big) , \\
P^{(2)}_{ij} & = & \sum_{k,p} \big( (\partial_i h^{k\overline{p}}) T_{kj\overline{p}} - (\partial_j h^{k\overline{p}}) T_{ki\overline{p}} \big) - \nu \big( S_i \tilde{\eta}_j - S_j\tilde{\eta}_i \big) .
\end{eqnarray*}
Here the terms with $\nu$ come from the derivatives of $c(S)$, including those in $\partial_i\partial_{\overline{j}}\Phi (S)$.

Let us first look at the terms with $\nu$ in $P^{(1)}_{x\overline{x}} - P^{(1)}_{z\overline{z}} + 2\re P^{(2)}_{xz}$. For a matrix $W$, write $\ell (W) = \sum_k \lambda_kW_{kk}$. By the definition of $\tilde{\eta}$ and $S$ we have
$$ S_i + \tilde{\eta}_i = \sum_k \lambda_k X_{ki\overline{k}} + b_i, \ \ \ \ \mbox{hence} \ \ \ \ \ S_x+\tilde{\eta}_x + \overline{\tilde{\eta}_z} = \ell (K) + b_x, \ \ \ S_z+\tilde{\eta}_z + \overline{\tilde{\eta}_x} = \ell (N) + b_z . $$
On the other hand, the terms with $\nu$ add up to $-\nu$ times
$$ |S_x|^2 - |S_z|^2 + 2\re \big( S_x (\overline{\tilde{\eta}_x} + \tilde{\eta}_z ) - S_z (\overline{\tilde{\eta}_z} + \tilde{\eta}_x )\big) \, = \, |S_x+\tilde{\eta}_x + \overline{\tilde{\eta}_z}|^2 - |S_z+\tilde{\eta}_z + \overline{\tilde{\eta}_x}|^2, $$
as $|\tilde{\eta}_x + \overline{\tilde{\eta}_z}|^2 = |\tilde{\eta}_z + \overline{\tilde{\eta}_x}|^2$. So these terms are equal to $-\nu |\ell (K)+b_x|^2 + \nu |\ell (N)+b_z|^2$. We would like to point out that this cancellation needs both the equation for $g$ and the one for $B$.

For the terms with derivatives of $h$, let us introduce the matrices $H^x$ and $H^z$ by
$$ (H^x)_{kp} = \frac{1}{\lambda_k} \partial_x h^{p\overline{k}}, \ \ \ \ \ (H^z)_{kp} = \frac{1}{\lambda_k} \partial_z h^{p\overline{k}}, \ \ \ \ \ \mbox{so that} \ \ \ \ell (H^x)=b_x, \ \ \ell (H^z)=b_z . $$
Here $\partial_x=\sum_i x_i\partial_i$, and similarly for $\partial_z$. Write $b'_x=\sum_p \partial_x\partial_{\overline{x}} h^{p\overline{p}}$ and $b'_z=\sum_p \partial_z\partial_{\overline{z}} h^{p\overline{p}}$. Let $(W,W')_{\lambda} = \re\sum_{k,p}\lambda_k W_{kp}\overline{W'_{kp}}$. From the definition of $K$ and $N$ and the skew-symmetry of $T$ we see that these terms add up to $2(K,H^x)_{\lambda} - 2(N,H^z)_{\lambda}+b'_x-b'_z$. Putting them together and using (\ref{raw}), we conclude that the coefficient of $\epsilon c$ in $({\mathcal L}G)[x,y]$ is
\begin{eqnarray*}
& & - \,|L|^2_{\lambda} - |N|^2_{\lambda} - \nu |\ell (K)+b_x|^2 + \nu |\ell (N)+b_z|^2 \\
& & + \, 2(K,H^x)_{\lambda} - 2(N,H^z)_{\lambda}+b'_x-b'_z .
\end{eqnarray*}

\vsv

{\em Step 5: the conclusion.} By the Cauchy-Schwarz inequality, $|\ell (W)|^2\leq (S-1)|W|^2_{\lambda}$ for any $W$. Since $\nu \leq \frac{1}{S}$, the sum of all the terms in the above coefficient which involve $N$ is
$$ - |N+H^z|^2_{\lambda} + \nu |\ell (N+H^z)|^2 + |H^z|^2_{\lambda} \, \leq \, |H^z|^2_{\lambda} . $$
So the coefficient is at most $2(K,H^x)_{\lambda}+ |H^z|^2_{\lambda} + b'_x-b'_z$.

It remains to estimate $H^x$, $H^z$ and $b'$. The metric $h$ and its derivatives are bounded in our fixed coordinate balls. Using the constant linear change of coordinates in Step~1 to achieve (\ref{normalization}), for $a=x$ or $z$ we have
$$ |\partial_a h^{p\overline{k}}| \leq C\sqrt{\lambda_k\lambda_p} \, |a|_h, \ \ \ \ \ |\partial_a\partial_{\overline{a}} h^{p\overline{p}}| \leq C\lambda_p |a|^2_h , \ \ \ \ \ |a|^2_h \leq (\tr_gh) |a|^2 \leq C(\tr_gg_0)|a|^2. $$
Therefore $|H^a|^2_{\lambda}+|b'_a| \leq CS(\tr_gg_0)|a|^2$. Since $|K|^2_{\lambda}\leq S|K|^2$ and $c\leq \frac{1}{S}$, we get
$$ 2\epsilon c \,|(K,H^x)_{\lambda}| \, \leq \, 2\epsilon c\, \sqrt{S}|K| \cdot \sqrt{CS\,\tr_gg_0}\,|x| \, \leq \, \frac{1}{2} |K|^2 + C(\tr_gg_0)|x|^2 . $$
By the same token, $|\Psi_{x\overline{x}}|+|\Psi_{z\overline{z}}|\leq C_w(\tr_gg_0)(|x|^2+|y|^2)$. Combining these with (\ref{Gunperturbed}), we obtain
$$ ({\mathcal L}G)[x,y] \, \leq \, -\frac{1}{2} \big( |K|^2+|L|^2\big) + C_w(\tr_gg_0) \big( |x|^2+|y|^2\big) . $$
By (\ref{raw2}) this is exactly (\ref{Gineq}). All the constants here are independent of $\epsilon$ and the initial metric, so the proof of the lemma is completed.
\end{proof}

\subsection{The bound on $\tr_gg_0$}

\begin{lemma} \label{lemma6}
Let $g(t)$ be a smooth solution to (\ref{flow}) on some time interval. Then ${\mathcal L}(\tr_gg_0)\leq C_w(\tr_gg_0)^2$, where the constant $C_w\geq 1$ is independent of $\epsilon \in [0,1]$ and the initial metric. Let $a_w=\frac{1}{2nC_w}$. If $g(0)\geq \delta g_0$, then $\tr_gg_0\leq \frac{2n}{\delta}$ holds for $0\leq t\leq a_w\delta$, as long as the solution exists. On this interval, the matrices $G$ and $G^{-1}$ are bounded in the fixed coordinate balls, by constants which may depend on the initial metric.
\end{lemma}

\begin{proof}
Let $A$ be a fixed smooth positive definite Hermitian matrix, and $W$ be either $G$, or the lower right block $\,^t\!g^{-1}$ of $G$, where $A$ is of the same size as $W$ and transforms in the dual way, so that $\tr(AW)$ is a global function on $M^n$. We claim that
\begin{equation} \label{trAW}
{\mathcal L}\,\tr(AW) \leq C_{A,w} (\tr_gg_0)\, \tr(AW) .
\end{equation}
Note that the inequality (\ref{Gineq}) also holds for the block $W=\,^t\!g^{-1}$ alone. This is because when $x=0$, the matrix $L$ in (\ref{KNL}) consists of the derivatives of this block, while $|K|^2\geq 0$ can be dropped, and the shift of $B$ does not affect this block.

To prove the claim, let us use the normalization (\ref{normalization}) at a given point. The coefficients of ${\mathcal L}$ at this point are $1+\epsilon c\lambda_k\in [1,2]$. Write
$$ q_1 = \sum_k \tr\big( A (\partial_k W)W^{-1}(\partial_{\overline{k}}W)\big) , \ \ \ \ \ q_2 = \sum_k \tr\big( W (\partial_{\overline{k}} A)A^{-1}(\partial_{k}A)\big) . $$
By (\ref{Gineq}), the term $\tr(A\,{\mathcal L}W)$ is at most $-\frac{1}{2}q_1+C_w(\tr_gg_0)\,\tr(AW)$. Let us first estimate the derivatives of $A$. For a constant vector $a$ write $\partial_a=\sum_i a_i\partial_i$. Since $A$ is a fixed smooth matrix, in the fixed coordinate balls we have
$$ (\partial_{\overline{a}} A)A^{-1}(\partial_{a}A) \leq C_A|a|^2_h\,A , \ \ \ \ \ \ - C_A|a|^2_h\,A \leq \partial_a\partial_{\overline{a}} A \leq C_A|a|^2_h\,A . $$
The normalization (\ref{normalization}) changes $W$ into $QWQ^{\ast}$ and $A$ into $(Q^{\ast})^{-1}AQ^{-1}$ for a constant invertible matrix $Q$. Under this change, all the matrices in the above inequalities are multiplied by $(Q^{\ast})^{-1}$ on the left and by $Q^{-1}$ on the right, so the inequalities still hold with the same constant $C_A$. In particular, $C_A$ does not depend on the shift of $B$, which could be large.

As $\sum_k |\partial_k|^2_h = \tr_gh\leq C\,\tr_gg_0$, the first inequality gives us $q_2\leq C_A(\tr_gg_0)\,\tr(AW)$. By the second one, the terms with two derivatives on $A$ are bounded by $C_A(\tr_gg_0)\,\tr(AW)$. Finally, the cross terms are bounded by $4\sqrt{q_1q_2}\leq \frac{1}{2}q_1 +8q_2$ by the Cauchy-Schwarz inequality. Adding these up, we get (\ref{trAW}).

Now take $W=\,^t\!g^{-1}$ and $A=\,^t\!g_0$. Then $\tr(AW)=\tr_gg_0$, and (\ref{trAW}) gives us ${\mathcal L}(\tr_gg_0)\leq C_w(\tr_gg_0)^2$. If $g(0)\geq \delta g_0$, then $\tr_gg_0\leq \frac{n}{\delta}$ at $t=0$. Comparing it with the solution to the ordinary differential equation $\frac{dy}{dt}=C_wy^2$, we get
$$ \tr_gg_0\leq \frac{n}{\delta -nC_wt} \leq \frac{2n}{\delta }, \ \ \ \ 0\leq t\leq a_w\delta . $$
Next take $W=G$ and let $A$ be the inverse of a fixed Hermitian metric on the bundle of $G$. Since $\tr_gg_0$ is bounded on this interval, by (\ref{trAW}) and the maximum principle we know that $\tr(AG)$ is bounded, hence $G$ is bounded from above. Since $\det (G)=1$, $G^{-1}$ is bounded as well.
\end{proof}

It is important here to apply (\ref{trAW}) to the whole matrix $G$, since bounds on $g$ and $g^{-1}$ alone do not control the torsion potential $B$. By (\ref{Gform}), the bounds on $G$ and $G^{-1}$ give us bounds on $g$, $g^{-1}$ and $B$. In particular, ${\mathcal L}$ is uniformly parabolic for this solution.

\subsection{Continuation of the solution}

\begin{lemma} \label{lemma7}
Let $g(t)$ be a smooth solution to (\ref{flow}) on $[0,t_1)$ with $0<t_1<\infty$ and $g(0)\in {\mathcal H}$. If $G$ and $G^{-1}$ are bounded in the fixed coordinate balls, then $g(t)$ can be extended smoothly beyond $t_1$.
\end{lemma}

\begin{proof}
In this proof all constants may depend on the bounds for $G$ and $G^{-1}$ along the given solution. With these bounds, the term $C_w(\tr_gg_0)G$ in (\ref{Gineq}) is bounded. The oscillation argument in Step~1 is similar to that in the proof of \cite[Proposition~5.16]{Streets}. Once we have the H\"older estimate for $G$, we estimate its derivatives by the maximum principle.

\vsv

{\em Step 1: the H\"older estimate.} By (\ref{Gineq}), for any constant unit vector $\xi \in {\mathbb C}^{2n}$ the function $G[\xi ]$ satisfies ${\mathcal L}(G[\xi])\leq C$. This is only a one-sided inequality, and the key here is that the equality $\det (G)=1$ will give us control in the other direction.

Suppose $m_1I\leq G\leq m_2I$ where $m_1$, $m_2$ are positive constants. For any two matrices $G_1$, $G_2$ in this range, let $A=\int_0^1\big( (1-s)G_1+sG_2\big)^{-1}ds$, so that $\frac{1}{m_2}I\leq A\leq \frac{1}{m_1}I$. We claim that one can choose a {\em fixed} finite set of unit vectors $\xi_1, \ldots , \xi_N$ in ${\mathbb C}^{2n}$ and constants $0<c_1<c_2$ such that any such $A$ can be written as
\begin{equation*}
A=\sum_{l=1}^N a_l\,\Pi (\xi_l), \ \ \ \ \ \Pi (\xi )=\overline{\xi}\,\,^t\!\xi , \ \ \ \ \ c_1\leq a_l\leq c_2 .
\end{equation*}
To see this, let $\{ \varepsilon_i\}$ be the standard basis of ${\mathbb C}^{2n}$. The matrices $\Pi (\xi )$, with $\xi$ being $\varepsilon_i$, $\frac{1}{\sqrt{2}}(\varepsilon_i+\varepsilon_j)$, or $\frac{1}{\sqrt{2}}(\varepsilon_i+\sqrt{-1}\varepsilon_j)$ where $i<j$, form a basis of the real vector space of all Hermitian matrices. Put a coefficient $c_0=\frac{1}{16n^2m_2}$ in front of each of these $4n^2$ matrices. Then take a finite set of $N_0$ points which is $\varrho$-dense in the unit sphere, and put a coefficient $\frac{1}{4m_2N_0}$ in front of each of the corresponding matrices. After subtracting all of these from $A$, the remainder is at least $\frac{1}{2m_2}I$. Take its spectral decomposition and replace each eigenvector by a nearby point in the $\varrho$-dense set. The error is at most $\frac{4n\varrho}{m_1}$, and can be expressed in terms of the basis above. When $\varrho$ is sufficiently small, the coefficients of the error are at most $\frac{c_0}{2}$ in absolute value, and the claim is proved.

Write $G_l=G[\xi_l]$. For two points $p$, $q$ in space-time, since $\log \det G(p)=\log \det G(q)=0$, by integrating the derivative of $\log \det$ along the line segment between $G(q)$ and $G(p)$ and using the above decomposition of $A$ we get
\begin{equation} \label{detone}
0 = \tr\big( A(G(p)-G(q))\big) = \sum_{l=1}^N a_l \big( G_l(p)-G_l(q)\big) .
\end{equation}
So if one of the differences $G_l(p)-G_l(q)$ is positive, then it is bounded by a constant times the sum of the absolute values of those which are negative.

Fix a time $t_0\in (0,t_1)$. For small $\varrho >0$ let ${\mathcal C}_{\varrho}=B_{\varrho}\times (t_0-\varrho^2, t_0]$, where $B_{\varrho}$ is a coordinate ball of radius $\varrho$, and let ${\mathcal C}^-=B_{\varrho /2}\times (t_0-\frac{3}{4}\varrho^2, t_0-\frac{1}{2}\varrho^2]$. Denote by $M_l(\varrho )$ and $m_l(\varrho )$ the supremum and infimum of $G_l$ on ${\mathcal C}_{\varrho}$, and write $O(\varrho )=\sum_l (M_l(\varrho )-m_l(\varrho ))$. Since $M_l(\varrho )-G_l$ is nonnegative on ${\mathcal C}_{\varrho}$ and ${\mathcal L}(M_l(\varrho )-G_l)\geq -C$, by the weak Harnack inequality (see the Euclidean case of \cite[Theorem 1.2]{KKL}, where the parabolic operator is $-{\mathcal L}$ in our notation, and the assumptions are satisfied since ${\mathcal L}$ is uniformly parabolic) there is a constant $p\in (0,1)$ such that
\begin{equation*}
\Big( \frac{1}{|{\mathcal C}^-|}\int_{{\mathcal C}^-} (M_l(\varrho )-G_l)^p\Big)^{\frac{1}{p}} \leq C\big( M_l(\varrho ) - M_l(\varrho/2) + \varrho^2\big) .
\end{equation*}
On the other hand, for $p_1\in {\mathcal C}^-$ and $p_2\in {\mathcal C}_{\varrho /2}$, it follows from (\ref{detone}) that
$$ G_k(p_1)-G_k(p_2) \leq C\sum_l \big( M_l(\varrho )-G_l(p_1)\big) . $$
Adding $M_k(\varrho )-G_k(p_1)$ to both sides and letting $G_k(p_2)$ tend to $m_k(\varrho /2)$, we get
$$ M_k(\varrho )-m_k(\varrho /2) \leq C\sum_l \big( M_l(\varrho )-G_l(p_1)\big) . $$
Taking the $p$-th power, averaging over $p_1\in {\mathcal C}^-$ and applying the weak Harnack inequality, we obtain, after summing over $k$,
$$ O(\varrho /2) \leq C\Big( \sum_l (M_l(\varrho )-M_l(\varrho /2)) + \varrho^2\Big) \leq C\big( O(\varrho )-O(\varrho /2)+\varrho^2\big) . $$
Therefore $O(\varrho /2)\leq \vartheta O(\varrho )+C\varrho^2$ for some constant $\vartheta <1$. By iteration we get a H\"older estimate for all $G_l$, hence for $G$ as the matrices $\Pi (\xi_l)$ span. The estimate is away from $t=0$ and is uniform for $t_0<t_1$.

\vsv

{\em Step 2: the first order derivatives.} Let $W$ be the vector formed by the real components of $G$ in a fixed coordinate ball. The lower right block of $G$ determines $g$, and then the upper right block determines $B$. So by (\ref{Lg}), (\ref{LB}) and their perturbed version we have
$$ {\mathcal L}W = \Theta (z,W,DW), $$
where $D$ stands for the spatial derivatives, and $\Theta$ is a polynomial in $DW$ of degree at most $2$. Here the coefficients of ${\mathcal L}$ depend only on $z$ and $W$, and the same operator ${\mathcal L}$ acts on all components of $W$. Write $q_m=|D^mW|^2$.

Let $W_0$ be the value of $W$ at the center of the top of a small cylinder. By Step 1, when the cylinder is small we have $|W-W_0|\leq \varrho_0$ on it, where $\varrho_0$ is to be chosen. Write $q_0=|W-W_0|^2$. Differentiating the equation and using the Cauchy-Schwarz inequality, we get
$$ {\mathcal L}q_1\leq -\lambda q_2+C(1+q_1^2), \ \ \ \ \ {\mathcal L}q_0\leq -\lambda q_1 + C $$
for some constant $\lambda >0$. Consider the function $f=(b+q_0)q_1$ with a small constant $b>0$. The cross term in ${\mathcal L}f$ is bounded by $C\varrho_0q_1\sqrt{q_2}\leq \frac{\lambda b}{2}q_2+ \frac{C\varrho_0^2}{b}q_1^2$. So the coefficient of $q_1^2$ in the upper bound of ${\mathcal L}f$ is at most $-\lambda +C(b+\varrho_0^2)+\frac{C\varrho_0^2}{b}$. We first choose $b$ small and then $\varrho_0$ small, and get
$$ {\mathcal L}f\leq -c_3f^2+C, \ \ \ \ \ c_3>0. $$
Let $\chi$ be a nonnegative cut-off function which vanishes near the bottom and the side of the cylinder, and is equal to $1$ on a smaller cylinder with the same top, with $|{\mathcal L}\chi|\leq C$ and $|D\chi |^2\leq C\chi$. At a positive maximum point of $\chi f$, which could be at the top of the cylinder, we have $Df=-\frac{f}{\chi}D\chi$, and the above inequality leads to $0\leq -c_3(\chi f)^2+C\chi f+C$. So $\chi f$ is bounded, and we get a bound on $q_1$ which is uniform up to $t_1$.

\vsv

{\em Step 3: the higher order derivatives.} This is similar. Once $q_1$ is bounded, by differentiating the equation we get ${\mathcal L}q_2\leq -\lambda q_3+C(1+q_2^{3/2})$. For $m\geq 3$, when the derivatives of order less than $m$ are bounded, we have ${\mathcal L}q_m\leq -\lambda q_{m+1}+C(1+q_m)$, since a product of two derivatives of order at least $m$ cannot appear in $D^m\Theta$ when $2(m-1)>m$. In both cases we have ${\mathcal L}q_{m-1}\leq -\lambda q_m+C$. Consider the function $f=(b+q_{m-1})q_m$, where this time $b$ is a large constant. Since $|Dq_{m-1}|\leq C\sqrt{q_m}$ and $|Dq_m|\leq 2\sqrt{q_mq_{m+1}}$, the cross term in ${\mathcal L}f$ is bounded by
$$ C q_m\sqrt{q_{m+1}} \leq \frac{\lambda b}{2}q_{m+1}+\frac{C}{b}q_m^2 , $$
where $C$ is independent of $b$. The first term on the right hand side is absorbed by the term $-\lambda (b+q_{m-1})q_{m+1}$ in $(b+q_{m-1}){\mathcal L}q_m$. When $b$ is sufficiently large, the second one is absorbed by the term $-\lambda q_m^2$ in $q_m{\mathcal L}q_{m-1}$. The remaining positive terms are at most $C_b(1+q_m^{3/2})$, which can also be absorbed by $-\lambda q_m^2$ up to a constant. Therefore ${\mathcal L}f\leq -c_bf^2+C_b$ for some constant $c_b>0$, and the cut-off argument in Step 2 gives us a bound on $q_m$. Thus by induction all the spatial derivatives of $W$ are bounded near $t_1$, and by the equation so are their time derivatives.

So $g(t)$ converges smoothly to a Hermitian metric $g(t_1)$ when $t\rightarrow t_1$. The $1$-form in (\ref{primitive}) is bounded in any $C^m$ norm near $t_1$, so by integrating it we see that $g(t_1)\in {\mathcal H}$. Now by Lemma \ref{lemma4} we can solve the equation with $g(t_1)$ as the new initial metric, and the proof of the lemma is completed.
\end{proof}

\subsection{The heat equation along the flow}

To prove (\ref{Hamilton}) we compute the evolution of the gradient using the Chern connection. We keep track of the term due to $\Psi$, since the estimate has to hold up to time $a_w\delta$ with a constant independent of $\delta$.

\begin{proof}[{\bf Proof of Proposition \ref{prop1}.}]
By Lemma \ref{lemma4}, Lemma \ref{lemma6} and Lemma \ref{lemma7}, the maximal existence time of the solution is larger than $a_w\delta$, and (\ref{Qbound}) holds. So we are only left with the proof of (\ref{Hamilton}). Let $\epsilon =0$, so ${\mathcal L}=\frac{\partial}{\partial t}-\Delta_g$ on functions. Let $f$ be a solution to the heat equation ${\mathcal L}f=0$ with $0<f(0)\leq A$. By the maximum principle we have $0<f\leq A$. Write $\alpha =\partial f$ and $\alpha_i=\partial_if$. We claim that
\begin{equation*}
{\mathcal L}\Big( \frac{|\alpha|^2_g}{f}\Big) \leq \frac{C_w}{\delta }\, \frac{|\alpha|^2_g}{f} .
\end{equation*}

Fix a point and use coordinates with $g_{i\overline{j}}=\delta_{ij}$ there. Let $X_{ki\overline{p}}=\partial_kg_{i\overline{p}}$ be as before, and write $f_{k\overline{p}}=\partial_k\partial_{\overline{p}}f$ and $z_i=\overline{\alpha}_i$. Differentiating the heat equation, we get ${\mathcal L}\alpha_i = -\sum_{k,p} X_{ik\overline{p}} f_{p\overline{k}}$. The calculation leading to (\ref{raw}), with the covector $s$ there replaced by $\alpha$, gives us
$$ {\mathcal L}|\alpha|^2_g = - ({\mathcal L}g)_{z\overline{z}} + 2\re\sum_i ({\mathcal L}\alpha_i)\overline{\alpha}_i - \sum_{k,p} |\alpha_{p,k}|^2 - \sum_{k,p} |f_{k\overline{p}}-X_{kz\overline{p}}|^2 , $$
where $\alpha_{p,k}=\partial_k\alpha_p-\sum_i X_{kp\overline{i}}\alpha_i$ is the covariant derivative with respect to the Chern connection. Now plug in (\ref{Lg}). The terms $|X_{kz\overline{p}}|^2$ cancel with each other, while the terms which are linear in $f_{k\overline{p}}$ add up to $-2\re\sum_{k,p} T_{zk\overline{p}} f_{p\overline{k}}$. So we get
$$ {\mathcal L}|\alpha|^2_g = - \sum_{k,p} |\alpha_{p,k}|^2 - \sum_{k,p} |f_{k\overline{p}}+T_{zk\overline{p}}|^2 - \Psi_{z\overline{z}} . $$
Next we apply ${\mathcal L}$ to the quotient $\frac{1}{f}|\alpha|^2_g$. Since ${\mathcal L}f=0$, after completing squares we get
$$ f{\mathcal L}\Big( \frac{|\alpha|^2_g}{f}\Big) = - \sum_{k,p} \Big| \alpha_{p,k} - \frac{\alpha_k\alpha_p}{f}\Big|^2 - \sum_{k,p} \Big| f_{k\overline{p}}+T_{zk\overline{p}} - \frac{\alpha_k\overline{\alpha}_p}{f}\Big|^2 - \Psi_{z\overline{z}} . $$
Here we used the fact that $\sum_k T_{zk\overline{p}}\,\overline{\alpha}_k = \sum_{i,k}T_{ik\overline{p}}\,\overline{\alpha}_i\overline{\alpha}_k=0$, due to the skew-symmetry of $T$, so the torsion does not contribute to the cross terms. As in the proof of Lemma \ref{lemma5} we have $|\Psi_{z\overline{z}}|\leq C_w(\tr_gg_0)|\alpha|^2_g$, so by (\ref{Qbound}) the claim is proved.

On the other hand, a direct computation gives us ${\mathcal L}\big( f\log \frac{A}{f}\big) = \frac{1}{f}|\alpha|^2_g$. Let $b=\frac{C_w}{\delta}$ be the constant in the claim. Then
$$ {\mathcal L}\Big( te^{-bt}\, \frac{|\alpha|^2_g}{f} \Big) \leq e^{-bt}\, \frac{|\alpha|^2_g}{f} \leq {\mathcal L}\Big( f\log \frac{A}{f}\Big) . $$
Since $f\log \frac{A}{f}\geq 0$ at $t=0$, by the maximum principle we get $te^{-bt}\frac{1}{f}|\alpha|^2_g \leq f\log \frac{A}{f}$ for any $t\in [0,a_w\delta ]$. As $bt\leq C_wa_w$, this gives us (\ref{Hamilton}), and the proof of Proposition \ref{prop1} is completed.
\end{proof}

\vspace{0.3cm}

\section{Absolute continuity of the dual measure}\label{sec5}

In this section and the next one, we fix a smooth positive volume form $\mu =w\,\omega_h^n$ with $\int_M\mu=1$, and consider the flow (\ref{flow}) with $\epsilon =0$. All constants may depend on $w$. Let us write
\begin{equation*}
{\mathcal D}(g,w) = \int_M \Big( \frac{1}{2}|T|^2_g+|\eta +\partial F|^2_g\Big) \mu .
\end{equation*}

\begin{lemma} \label{lemma13}
Along the flow (\ref{flow}) with $\epsilon =0$ we have
\begin{equation} \label{entropy}
\Big( \frac{\partial}{\partial t}-\Delta_g\Big) F = |T|^2_g, \ \ \ \ \ \ \frac{d}{dt} E_{\mu}(g) = {\mathcal D}(g,w) .
\end{equation}
Also, there is a constant $C$ depending only on $n$ such that for any $g\in {\mathcal H}$ it holds that
\begin{equation} \label{DT}
\int_M \big( |T|^2_g + |\eta|^2_g + |\partial F|^2_g\big) \mu \leq C\,{\mathcal D}(g,w).
\end{equation}
In particular, if $E_{\mu}$ attains its maximum at a smooth metric $g\in {\mathcal H}$, then $g$ is K\"ahler and $\omega_g^n$ is a constant multiple of $\mu$.
\end{lemma}

\begin{proof}
Taking the trace in (\ref{flowcoord}) and using (\ref{etatrace}), we get
$$ \frac{\partial}{\partial t}F = \tr_g\Big( \frac{\partial}{\partial t}g\Big) = 2\re \sum_{i,j}g^{i\overline{j}}\partial_{\overline{j}}\eta_i + \Delta_gF = |T|^2_g+\Delta_gF . $$
By (\ref{etatrace}) and (\ref{parts1}) with $\alpha =\eta$, and by (\ref{parts2}) with $f_1=1$ and $f_2=F$, we have
$$ \frac{1}{2}\int_M |T|^2_g\, \mu = \int_M (\eta , \eta +\partial F)_g \,\mu , \ \ \ \ \ \ \int_M (\Delta_gF)\, \mu = \int_M (\partial F, \eta +\partial F)_g \,\mu . $$
The sum of the two right hand sides is $\int_M |\eta +\partial F|^2_g\,\mu$, so the second equality in (\ref{entropy}) follows. The inequality (\ref{DT}) holds since $|\eta |^2_g\leq n|T|^2_g$. Finally, if $g$ is a maximum, then by running the flow from $g$ we see that ${\mathcal D}(g,w)=0$, so $T=0$ and $\partial F=0$ by (\ref{DT}).
\end{proof}

For comparison, Streets' formula \cite[Lemma~6.1]{Streets}, with the reference metric chosen to have volume form $\mu$, gives
\begin{equation*}
\Big(\frac{\partial}{\partial t}-\Delta_g\Big)F=|T|_g^2-\tr_g\Psi
\end{equation*}
along the standard pluriclosed flow. If this flow starts at $g\in {\mathcal H}$, the same integration by parts as in the proof of (\ref{entropy}) gives
\begin{equation*}
\left.\frac{d}{dt}\right|_{t=0}\int_M\log\frac{\omega_{g(t)}^n}{\mu}\,\mu
= {\mathcal D}(g,w)-\int_M(\tr_g\Psi)\,\mu .
\end{equation*}
The last term has no sign in general. Adding $\Psi$ to the standard flow cancels this term and at the same time keeps the Aeppli class fixed.

In general we do not assume the existence of a smooth maximum. The main result of this section is the following:

\begin{proposition} \label{prop2}
The singular part ${\mathcal B}_s$ of the dual measure in Lemma \ref{lemma3} is zero. In particular,
\begin{equation} \label{nosingular}
\int_M (\tr_{\hat{g}}g_0)\,\mu = n, \ \ \ \ \ \mbox{and} \ \ \ \ \int_M \tr_{\hat{g}}\big( (da)^{1,1}\big) \,\mu =0
\end{equation}
for any smooth real $1$-form $a$.
\end{proposition}

The idea is to find a cut-off function which is close to $1$ on most of $M^n$, while ${\mathcal B}_s$ has only a small contribution on its support. We want to apply the identity ${\mathcal B}((d(\chi a))^{1,1})=0$ to such a cut-off function $\chi$. By (\ref{duality}), when $g$ is a near maximum ${\mathcal B}_s(g)$ is small, so most of ${\mathcal B}_s(g_0)$ has to come from the places where $\tr_gg_0$ is large. Thus it is natural to take $\chi$ to be a function of $\tr_gg_0$. The trouble is that we have no control on its gradient. We will overcome this by replacing $\tr_gg_0$ with a solution to the heat equation which dominates it, for which the gradient estimate (\ref{Hamilton}) is available.

\begin{proof}
We will divide the proof into four steps. Let $0<\delta <\frac{1}{2}$, and let $a_w$ be the constant in Proposition \ref{prop1}.

\vsv

{\em Step 1: the metrics $g(t)$.} Choose $g_{\delta}\in {\mathcal H}$ with $\sup E_{\mu}-E_{\mu}(g_{\delta})\leq \delta^2$, and let $g(t)$, $0\leq t\leq a_w\delta$, be the solution to the flow with initial metric $g(0)=(1-\delta )g_{\delta}+\delta g_0$. This is possible by Proposition \ref{prop1}, since $g(0)\in {\mathcal H}$ and $g(0)\geq \delta g_0$. By the concavity of $E_{\mu}$ we have $\sup E_{\mu}-E_{\mu}(g(0))\leq C\delta$. Since $E_{\mu}$ is non-decreasing along the flow, by (\ref{duality}) and (\ref{entropy}) we get
\begin{equation} \label{gap}
\int_M D(\hat{g},g)\,\mu + {\mathcal B}_s(g) \leq C\delta \ \ \ (0\leq t\leq a_w\delta ), \ \ \ \ \ \ \ \int_0^{a_w\delta}\!\! \int_M |\eta +\partial F|^2_g\,\mu \,dt\leq C\delta .
\end{equation}
Next we claim that
\begin{equation*}
\int_M (\tr_gg_0)\,\mu \leq C, \ \ \ \ 0\leq t\leq a_w\delta .
\end{equation*}
By part (v) of Lemma \ref{lemma3}, we have $\tr_gg_0\leq 2\,\tr_{\hat{g}}g_0$ outside of a set with $\mu$-measure at most $C\delta$. The integral of $2\,\tr_{\hat{g}}g_0$ is at most $2n$ since ${\mathcal B}(g_0)=n$, while on the exceptional set we use $\tr_gg_0\leq \frac{2n}{\delta}$ from (\ref{Qbound}). So the claim holds.

\vsv

{\em Step 2: the heat majorant.} Let $f$ be the solution to the heat equation $\frac{\partial}{\partial t}f=\Delta_gf$ on $[0,a_w\delta ]$ with $f=\delta \,\tr_gg_0$ at $t=0$. By (\ref{Qbound}) we have ${\mathcal L}(\tr_gg_0)\leq \frac{C}{\delta}\,\tr_gg_0$. Also, $\tr_gg_0\leq \frac{n}{\delta}$ at $t=0$. So by the maximum principle we get
\begin{equation} \label{majorant}
e^{-Ct/\delta}\,\delta \,\tr_gg_0 \leq f \leq n, \ \ \ \ 0\leq t\leq a_w\delta .
\end{equation}
We claim that at the end time it holds that
\begin{equation} \label{fsmall}
\int_M f\,\mu \leq C\delta \ \ \ \ \mbox{at} \ \ t=a_w\delta .
\end{equation}
By (\ref{parts2}) with $f_1=f_2=f$, and by $f\leq n$, we have
$$ \frac{d}{dt}\int_M f^2\mu = -2\int_M |\partial f|^2_g\,\mu + 2\int_M f (\partial f, \eta +\partial F)_g\,\mu \leq -\int_M |\partial f|^2_g\,\mu + C\int_M |\eta +\partial F|^2_g\,\mu . $$
At $t=0$ we have $\int_M f^2\mu \leq n\int_M f\mu = n\delta \int_M (\tr_gg_0)\mu \leq C\delta$. So by integrating the above and using (\ref{gap}), we obtain $\int_0^{a_w\delta}\!\int_M |\partial f|^2_g\,\mu\, dt\leq C\delta$. On the other hand, $\frac{d}{dt}\int_M f\mu = \int_M (\partial f,\eta +\partial F)_g\mu$, so (\ref{fsmall}) follows from the Cauchy-Schwarz inequality and (\ref{gap}).

\vsv

{\em Step 3: the cut-off function.} From now on, we fix $t=a_w\delta$, and write $g$ and $f$ for their values at this time. Let $0<s<\frac{1}{4}$ be a constant. Take a smooth cut-off function $\chi_s$ on ${\mathbb R}$ with $0\leq \chi_s\leq 1$, $|\chi'_s|\leq \frac{C}{s}$, which is equal to $1$ on $(-\infty ,s]$ and $0$ on $[2s,\infty )$. Let $\chi =\chi_s(f)$ and $U=\{ s\leq f\leq 2s\}$. Then $d\chi$ is supported in $U$, and $|d\chi |_g\leq C|\partial \log f|_g$ there. So by (\ref{Hamilton}) and (\ref{fsmall}) we have
\begin{equation} \label{cut}
|d\chi |^2_g \leq \frac{C}{\delta} \log \frac{n}{s}, \ \ \ \ \ \ \mu (U)\leq \mu (\{ f\geq s\}) \leq \frac{C\delta}{s} .
\end{equation}

Let us see how the two parts of the measure ${\mathcal B}$ behave on the support of $\chi$. On $\{ f\leq 2s\}$, we have $\tr_gg_0\leq \frac{Cs}{\delta}$ by (\ref{majorant}), hence $g_0\leq (\tr_gg_0)\,g\leq \frac{Cs}{\delta}g$. As ${\mathcal B}_s(g)\leq C\delta$ by (\ref{gap}), we get
\begin{equation} \label{singularcontrol}
\int_{\{ f\leq 2s\} } {\mathcal B}_s(g_0) \leq Cs, \ \ \ \ \ \ \ {\mathcal B}_s(g) \leq C\delta .
\end{equation}
For the other part, since $x\leq C(1+x-1-\log x)$ for any $x>0$, we have
\begin{equation} \label{accontrol}
\int_U (\tr_{\hat{g}}g)\,\mu \leq C\mu (U)+C\int_M D(\hat{g},g)\,\mu \leq C_s\delta .
\end{equation}
Also, for fixed $s$, we have $\int_U(\tr_{\hat{g}}g_0)\mu \rightarrow 0$ as $\delta \rightarrow 0$, since $\mu (U)\rightarrow 0$ and $\tr_{\hat{g}}g_0$ is integrable.

Now let $a$ be any {\em fixed} smooth real $1$-form on $M^n$. We claim that for a functional ${\mathcal B}'$ which is either ${\mathcal B}_s$ or the first term on the right hand side of (\ref{Lebesgue}), it holds that
\begin{equation} \label{cross}
\big| {\mathcal B}'\big( (d\chi \wedge a)^{1,1}\big) \big| \leq C_a \Big( \int_U |d\chi|^2_g \,{\mathcal B}'(g)\Big)^{\frac{1}{2}} \Big( \int_U {\mathcal B}'(g_0)\Big)^{\frac{1}{2}} .
\end{equation}
Indeed, let $\tau$ be the positive measure defined by $\int_M \varphi\,d\tau={\mathcal B}'(\varphi g_0)$ for $\varphi\in C^0(M,\mathbb R)$. By positivity, the matrix entries of ${\mathcal B}'$ in a local frame are absolutely continuous with respect to $\tau$. Thus locally ${\mathcal B}'(k)=\int\tr(bk)\,d\tau$, where $b\geq 0$ and $\tr(bg_0)=1$ for $\tau$-almost every point. With respect to the semipositive Hermitian form $b$ on $(1,0)$-forms, the squared norms of $\partial \chi$ and $a^{1,0}$ are bounded by $|d\chi |^2_g$ times $\tr(bg)$ and $C_a$ times $\tr(bg_0)$, respectively. This follows at once by taking a unitary frame for $g$ in the first case and for $g_0$ in the second. Applying the Cauchy-Schwarz inequality first to $b$ and then with respect to $\tau$, we get (\ref{cross}).

By (\ref{cut}), (\ref{singularcontrol}), (\ref{accontrol}) and (\ref{cross}), we conclude that
\begin{eqnarray}
&& \big| {\mathcal B}_s\big( (d\chi \wedge a)^{1,1}\big) \big| \leq C_a \sqrt{ s\log (n/s)} , \label{cross1} \\
&& \int_M \tr_{\hat{g}} \big( (d\chi \wedge a)^{1,1}\big) \,\mu \longrightarrow 0 \ \ \ \mbox{as} \ \delta \rightarrow 0 \ \mbox{with} \ s \ \mbox{fixed}. \label{cross2}
\end{eqnarray}

\vsv

{\em Step 4: the conclusion.} By part (i) of Lemma \ref{lemma3} we have ${\mathcal B}\big( (d(\chi a))^{1,1}\big) =0$, where $d(\chi a)=d\chi \wedge a+\chi da$. Let us examine the terms with $\chi da$. By (\ref{singularcontrol}), we have $|{\mathcal B}_s(\chi (da)^{1,1})|\leq C_as$. For fixed $s$, $\chi$ is equal to $1$ outside $\{f\geq s\}$, whose $\mu$-measure tends to zero as $\delta \rightarrow 0$ by (\ref{cut}). Since $|\tr_{\hat{g}}((da)^{1,1})|$ is bounded by the integrable function $C_a\tr_{\hat{g}}g_0$, $\int_M \tr_{\hat{g}}(\chi (da)^{1,1})\mu$ converges to $\int_M \tr_{\hat{g}}((da)^{1,1})\mu$ by the absolute continuity of the integral. Combining these with (\ref{cross1}) and (\ref{cross2}), we let $\delta \rightarrow 0$ first and then $s\rightarrow 0$, and get
$$ \int_M \tr_{\hat{g}}\big( (da)^{1,1}\big) \,\mu =0, \ \ \ \ \mbox{hence} \ \ \ \ {\mathcal B}_s\big( (da)^{1,1}\big) =0 . $$
Since this holds for any smooth real $1$-form $a$, the functional ${\mathcal B}_s$ takes the same value on all the metrics in ${\mathcal H}$. In particular, for the metric $g=g(a_w\delta )$ above we have ${\mathcal B}_s(g_0)={\mathcal B}_s(g)\leq C\delta$ for any $\delta$, so ${\mathcal B}_s(g_0)=0$. As $g_0$ is positive definite, this means that ${\mathcal B}_s=0$. The first equality in (\ref{nosingular}) now follows from ${\mathcal B}(g_0)=n$. This completes the proof of the proposition.
\end{proof}

\vspace{0.3cm}

\section{The volume of the Aeppli class}\label{sec6}

In this section we prove part (i) of Theorem \ref{thm2}, and derive some consequences of it. As in the previous section, we start with a fixed volume form $\mu =w\,\omega_h^n$ and consider the flow (\ref{flow}) with $\epsilon =0$.

In the proof of Proposition \ref{prop2}, the initial metric satisfies $\sup E_{\mu}-E_{\mu}(g(0))=O(\delta )$. Since the length of the time interval is $a_w\delta$, this only says that the average of ${\mathcal D}(g(t),w)$ in $t$ is bounded. Now that we know ${\mathcal B}_s=0$, we can do better:

\begin{lemma} \label{lemma8}
For each sufficiently small $\delta >0$, there exists $g(0)\in {\mathcal H}$ such that $g(0)\geq \delta g_0$, and $\sup E_{\mu}-E_{\mu}(g(0))=o(\delta )$ as $\delta \rightarrow 0$.
\end{lemma}

\begin{proof}
Let $\{ g_j\}$ be a maximizing sequence for $E_{\mu}$ which converges to $\hat{g}$ almost everywhere. Fix $0<\delta <\frac{1}{2}$ and write $\delta_1=\frac{\delta}{1-\delta}$. Then
$$ E_{\mu}\big( (1-\delta )g_j+\delta g_0\big) = E_{\mu}(g_j) + n\log (1-\delta ) + \int_M \log \det (I+\delta_1g_j^{-1}g_0)\,\mu . $$
Here and below $g^{-1}g_0$ means the endomorphism whose eigenvalues are those of $g_0$ with respect to $g$. The last integrand is nonnegative, so by Fatou's lemma the lower limit of the last integral is at least
$$ I_{\delta} = \int_M \log \det (I+\delta_1\hat{g}^{-1}g_0)\,\mu . $$
As $\delta \rightarrow 0$, the quotient of the integrand by $\delta$ converges to $\tr_{\hat{g}}g_0$, and it is bounded by $2\,\tr_{\hat{g}}g_0$. So by the dominated convergence theorem and the first equality in (\ref{nosingular}), we get $I_{\delta}=n\delta +o(\delta )$. This is the place where the vanishing of ${\mathcal B}_s$ is needed. Now for each $\delta$ we choose $j$ sufficiently large, so that the last integral is at least $I_{\delta}-\delta^2$ and $E_{\mu}(g_j)\geq \sup E_{\mu}-\delta^2$. Let $g(0)=(1-\delta )g_j+\delta g_0$, then
$$ 0\leq \sup E_{\mu}-E_{\mu}(g(0)) \leq 2\delta^2-n\log (1-\delta )-I_{\delta} = o(\delta ). $$
This completes the proof of the lemma.
\end{proof}

\begin{proposition} \label{prop3}
There exists a family of metrics $g_{\delta}\in {\mathcal H}$ with $E_{\mu}(g_{\delta})\rightarrow \sup E_{\mu}$ as $\delta \rightarrow 0$, such that
\begin{equation*}
g_{\delta}^{-1} \longrightarrow \hat{g}^{-1} \ \ \mbox{in} \ L^1(\mu ), \ \ \ \ \ \ \log \frac{\omega_{g_{\delta}}^n}{\mu} \longrightarrow \sup E_{\mu} \ \ \mbox{in} \ L^1(\mu ) .
\end{equation*}
Consequently, the measurable $(1,1)$-form $\omega_{\hat{g}}$ associated with $\hat{g}$ satisfies
\begin{equation} \label{volumehat}
\log \frac{\omega_{\hat{g}}^n}{\mu} = \sup E_{\mu} \ \ \mbox{almost everywhere},
\end{equation}
while $\omega_{\hat{g}}^{n-1}$ has $L^1$ coefficients and $d(\omega_{\hat{g}}^{n-1})=0$ in the sense of currents.
\end{proposition}

\begin{proof}
Run the flow (\ref{flow}) with $\epsilon =0$ on $[0,a_w\delta ]$, with the initial metric $g(0)$ given by Lemma \ref{lemma8}. By (\ref{entropy}), the integral of ${\mathcal D}(g(t),w)$ over this interval is at most $\sup E_{\mu}-E_{\mu}(g(0))=o(\delta )$. So there exists $t\in [\frac{1}{2}a_w\delta ,a_w\delta ]$ at which ${\mathcal D}(g(t),w)=o(1)$. Let $g_{\delta}$ be $g(t)$ at this time. By (\ref{DT}) we have
\begin{equation} \label{small}
\int_M \big( |T|^2_g+|\eta +\partial F|^2_g+|\partial F|_g^2\big) \mu = o(1) \ \ \ \ \mbox{for} \ g=g_{\delta}.
\end{equation}
Since $E_{\mu}$ is non-decreasing along the flow, we have $\sup E_{\mu}-E_{\mu}(g_{\delta})=o(\delta )$. So by Lemma \ref{lemma3}, $g_{\delta}$ converges to $\hat{g}$ in measure, and $g_{\delta}^{-1}\leq 2\hat{g}^{-1}$ holds outside of a set $U_{\delta}$ with $\mu (U_{\delta})=o(\delta )$. On the other hand, the inverse matrix $g_{\delta}^{-1}$ is bounded by $C\,\tr_gg_0$, and $\tr_gg_0\leq \frac{2n}{\delta}$ by (\ref{Qbound}). So the integral of $|g_{\delta}^{-1}|$ on $U_{\delta}$ goes to zero. Therefore the inverse matrices $g_{\delta}^{-1}$ are uniformly integrable, and the first limit in the proposition follows.

For the second limit, note that $|\alpha|^2_h\leq (\tr_hg)|\alpha |^2_g$ for any $(1,0)$-form $\alpha$. So by the Cauchy-Schwarz inequality, (\ref{mass}) and (\ref{small}) we have
$$ \int_M |\partial F|_h\,\mu \leq \Big( \int_M (\tr_hg_{\delta})\,\mu \Big)^{\frac{1}{2}} \Big( \int_M |\partial F|^2_{g_{\delta}}\,\mu \Big)^{\frac{1}{2}} \longrightarrow 0, $$
where $F=\log (\omega_{g_{\delta}}^n/\mu )$. Since $M^n$ is connected, by the Poincar\'e inequality $F$ minus its average $E_{\mu}(g_{\delta})$ goes to zero in $L^1(\mu )$, so $F\rightarrow \sup E_{\mu}$ in $L^1(\mu )$. This proves the second limit.

Since $g_{\delta}$ converges to $\hat{g}$ in measure, we get (\ref{volumehat}). Write $c=\exp (\sup E_{\mu})$. Then for any smooth real $(1,1)$-form $k$ we have
$$ n\,k\wedge \omega_{\hat{g}}^{n-1} = (\tr_{\hat{g}}k)\, \omega_{\hat{g}}^n = c\, (\tr_{\hat{g}}k)\,\mu $$
almost everywhere. Since $\tr_{\hat{g}}g_0$ is integrable, so are the coefficients of $\omega_{\hat{g}}^{n-1}$. Letting $k=(da)^{1,1}$ and integrating over $M^n$, by (\ref{nosingular}) we get $d(\omega_{\hat{g}}^{n-1})=0$.
\end{proof}

Note that we do not claim any regularity for $\hat{g}$. Also, the closedness here is for $\omega_{\hat{g}}^{n-1}$, not for $\omega_{\hat{g}}$.

\begin{proof}[{\bf Proof of part (i) of Theorem \ref{thm2}.}]
Let $\nu$ be another smooth positive volume form on $M^n$ with $\int_M\nu =1$, and let $g_{\delta}$ be the metrics in Proposition \ref{prop3} for $\mu$. Since $\nu /\mu$ is bounded, $\log (\omega_{g_{\delta}}^n/\mu )$ converges to $\sup E_{\mu}$ also in $L^1(\nu )$. Therefore
\begin{equation*}
\sup E_{\nu} \geq \lim_{\delta \rightarrow 0} E_{\nu}(g_{\delta}) = \lim_{\delta \rightarrow 0} \int_M \Big( \log \frac{\omega_{g_{\delta}}^n}{\mu} - \log \frac{\nu}{\mu}\Big) \nu = \sup E_{\mu} - \int_M \Big( \log \frac{\nu}{\mu}\Big) \,\nu .
\end{equation*}
Write $\mu =w\,\omega_h^n$ and $\nu =w'\omega_h^n$. Since $\log x\leq x-1$, the last integral satisfies
\begin{equation*}
\int_M w' \log \frac{w'}{w}\,\omega_h^n \leq \int_M w'\, \frac{w'-w}{w}\,\omega_h^n = \int_M \frac{(w'-w)^2}{w}\,\omega_h^n .
\end{equation*}
The point is that the right hand side is {\em quadratic} in $w'-w$. Divide the line segment between $\mu$ and $\nu$ into $N$ equal parts. The densities on the segment are all bounded from below by a positive constant. So by applying the above two inequalities to consecutive points, in both directions, we see that the suprema for two consecutive points differ by at most $C/N^2$, hence $|\sup E_{\mu}-\sup E_{\nu}|\leq C/N$. Letting $N\rightarrow \infty$, we get $\sup E_{\mu}=\sup E_{\nu}$. That is, $\sup E_{\mu}$ is independent of $\mu$.

Now for any $g\in {\mathcal H}$, take $\nu =\omega_g^n/ \int_M\omega_g^n$. Then
$$ \log \int_M \omega_g^n = E_{\nu}(g) \leq \sup E_{\nu} = \sup E_{\mu} . $$
This means that $\log V\leq \sup E_{\mu}$, so $V$ is finite. On the other hand, by Jensen's inequality we have $E_{\mu}(g)\leq \log \int_M\omega_g^n\leq \log V$ for any $g\in {\mathcal H}$, hence $\sup E_{\mu}\leq \log V$. So $\sup E_{\mu}=\log V$ and the proof is completed.
\end{proof}

The finiteness of $V$ gives us a bound on the mixed volumes. This will be used in \S \ref{sec10}.

\begin{corollary} \label{cor1}
For any $g\in {\mathcal H}$ and any $0\leq k\leq n$, it holds that
\begin{equation*}
\int_M \omega_g^k\wedge \omega_0^{n-k} \leq \frac{2^nV}{\binom{n}{k}} .
\end{equation*}
In particular, let $e_2(g)$ be the second elementary symmetric function of the eigenvalues $\lambda_1, \ldots ,\lambda_n$ of $g$ with respect to $h$. Then there is a constant $C$ depending only on $h$ and $g_0$ such that
\begin{equation} \label{e2}
\int_M e_2(g)\,\omega_h^n \leq C, \ \ \ \ \ e_2(g) = \sum_{i<k}\lambda_i\lambda_k = \binom{n}{2} \frac{\omega_g^2\wedge \omega_h^{n-2}}{\omega_h^n} .
\end{equation}
\end{corollary}

\begin{proof}
Since $\frac{1}{2}(g+g_0)\in {\mathcal H}$, its volume is at most $V$. Expanding $(\omega_g+\omega_0)^n$ and noting that each term is nonnegative, we get the first inequality. Letting $k=2$ and using $\omega_h\leq C\omega_0$, we get (\ref{e2}).
\end{proof}

Next let us consider how the limit metric $\hat{g}$ depends on $\mu$. We will denote by $\hat{g}_w$ the measurable metric in Lemma \ref{lemma3} for $\mu =w\,\omega_h^n$. By (\ref{nosingular}), (\ref{volumehat}) and part (i) of Theorem \ref{thm2}, we have
\begin{equation} \label{ghatw}
\omega_{\hat{g}_w}^n = Vw\,\omega_h^n \ \ \mbox{almost everywhere}, \ \ \ \ \ \int_M (\tr_{\hat{g}_w}g_0)\, w\,\omega_h^n=n.
\end{equation}

\begin{lemma} \label{lemma9}
Let $w$ and $w'$ be smooth positive functions on $M^n$ with $\int_Mw\,\omega_h^n=\int_Mw'\omega_h^n=1$. Then
\begin{equation*}
\int_M D(\hat{g}_w, \hat{g}_{w'})\, w\,\omega_h^n \leq \int_M w\log \frac{w}{w'}\,\omega_h^n ,
\end{equation*}
where $D$ is defined by (\ref{defect}). In particular, if $w'$ converges to $w$ smoothly, then $\hat{g}_{w'}$ converges to $\hat{g}_w$ in measure.
\end{lemma}

\begin{proof}
Write $\mu =w\,\omega_h^n$, and let $g_{\delta}$ be the metrics in Proposition \ref{prop3} for the volume form $w'\omega_h^n$. Since $\log (\omega_{g_{\delta}}^n/(w'\omega_h^n))$ converges to $\log V$ in $L^1$, we have
$$ \log V - E_{\mu}(g_{\delta}) = \log V - \int_M \Big( \log \frac{\omega_{g_{\delta}}^n}{w'\omega_h^n}\Big) w\,\omega_h^n + \int_M w\log \frac{w}{w'}\,\omega_h^n \longrightarrow \int_M w\log \frac{w}{w'}\,\omega_h^n . $$
By (\ref{duality}), the left hand side is equal to the integral of $D(\hat{g}_w,g_{\delta})w\,\omega_h^n$. Since a subsequence of $g_{\delta}$ converges to $\hat{g}_{w'}$ almost everywhere, the inequality in the lemma follows from Fatou's lemma. When $w'\rightarrow w$ smoothly, its right hand side goes to zero, so $\hat{g}_{w'}\rightarrow \hat{g}_w$ in measure by the same argument as in the proof of part (iv) of Lemma \ref{lemma3}.
\end{proof}

\vspace{0.3cm}

\section{An inequality for the logarithm of the trace}\label{sec7}

Now we turn to part (ii) of Theorem \ref{thm2}. In (\ref{small}) we have seen that there are nearly maximizing metrics $g$ for which the integral of $|T|^2_g$ is small. This is not enough for us to produce a closed limit, since the norm is taken with respect to $g$ itself, and $g$ could be very large compared with the fixed metric $h$. The purpose of this section is to establish an estimate on $r=\log S$, which controls the error when we cut off the set where $S$ is large. It comes from a Chern-Lu type computation, where the trace of $g$ is taken with respect to $h$, while the Laplacian is that of $g$.

{\em From now on, all integrals without specified measure are over $M^n$ with respect to $\omega_h^n$, namely, $\int f=\int_M f\omega_h^n$.} We will also denote by $C$ constants which depend only on $(M^n,h,g_0)$ and $\kappa$. Recall that $S=1+\tr_hg$, $r=\log S$, and $v=\frac{w}{S}$.

For a $(1,0)$-form $\alpha$, let $\mathrm{div}_h\alpha = \re\sum_{i,j} h^{i\overline{j}}\partial_{\overline{j}}\alpha_i$. Since $h$ is balanced, by (\ref{parts1}) and (\ref{parts2}) with $g=h$ and $\mu=\omega_h^n$ we have
\begin{equation} \label{partsh}
\int f\,\mathrm{div}_h\alpha = - \int (\partial f,\alpha )_h, \ \ \ \ \ \ \int f_1\Delta_hf_2 = -\int (\partial f_1,\partial f_2)_h
\end{equation}
for any real functions $f$, $f_1$, $f_2$.

\subsection{The second Ricci curvature}\label{secRicci}

Let $g\in {\mathcal H}$. Under a local unitary frame of $g$, denote by
$$ Ric^{(1)}_{i\overline{j}} = \sum_s R_{i\overline{j}s\overline{s}}, \ \ \ \ \ Ric^{(2)}_{i\overline{j}} = \sum_s R_{s\overline{s}i\overline{j}}, \ \ \ \ \ A_{i\overline{j}} = \sum_{r,s} T^r_{is}\overline{T^r_{js}} $$
the first and second Ricci curvature of the Chern connection, and the Hermitian tensor $A$ associated with the torsion. Setting $k=\ell =s$ in (\ref{SKT}) and summing over $s$, we get
$$ A_{i\overline{j}} = Ric^{(1)}_{i\overline{j}} - \sum_s R_{s\overline{j}i\overline{s}} + Ric^{(2)}_{i\overline{j}} - \sum_s R_{i\overline{s}s\overline{j}} . $$
On the other hand, since $\sum_s T^s_{is}=-\eta_i$, the Bianchi identity (\ref{Bianchi}) and its conjugation give us
$$ \sum_s R_{s\overline{j}i\overline{s}} = Ric^{(1)}_{i\overline{j}} - \eta_{i,\overline{j}}, \ \ \ \ \ \sum_s R_{i\overline{s}s\overline{j}} = Ric^{(1)}_{i\overline{j}} - \overline{\eta_{j,\overline{i}}} . $$
Therefore we have
\begin{equation*}
- Ric^{(2)}_{i\overline{j}} = \eta_{i,\overline{j}} + \overline{\eta_{j,\overline{i}}} - Ric^{(1)}_{i\overline{j}} - A_{i\overline{j}} .
\end{equation*}
This is the only curvature identity that we will need, and it does not require any assumption on the sign of the curvature. The tensor $A$ is semi-positive. Choose the unitary frame so that $h^{-1}$ is diagonal, with $\lambda_1, \ldots ,\lambda_n$ being the eigenvalues of $g$ with respect to $h$. Then by the skew-symmetry of $T$ we have
\begin{equation*}
\tr_hA = \sum_{i,s,r} \lambda_i|T^r_{is}|^2 = \frac{1}{2} \sum_{i\neq s}\sum_r (\lambda_i+\lambda_s)|T^r_{is}|^2 \leq \frac{1}{2}(S-1)|T|^2_g .
\end{equation*}
In local holomorphic coordinates, $-Ric^{(1)}_{i\overline{j}} = \partial_i\partial_{\overline{j}}\log \det (g)$. Since $\log \det (g)$ is equal to $F+\log w+\log \det (h)$ plus a constant, by taking the trace of the above identity for $Ric^{(2)}$ with respect to $h$ we get
\begin{equation} \label{traceRic2}
-\tr_hRic^{(2)} \geq \Delta_h\log w + \mathrm{div}_h(2\eta +\partial F) - \frac{1}{2}(S-1)|T|^2_g - C ,
\end{equation}
where the constant $C$ is the bound for $\Delta_h\log \det (h)$.

\subsection{The inequality for $\log S$}

Fix a point and let $\lambda_i$ be as above. We choose a local {\em holomorphic} frame $\{ e_1, \ldots ,e_n\}$ of the holomorphic tangent bundle near the point, such that at the point it is unitary with respect to $g$, $h^{-1}$ is diagonal, and $\nabla^he_i=0$, where $\nabla^h$ is the Chern connection of $h$. Such a frame always exists, as one can always find a holomorphic frame which is normal at the point for $\nabla^h$, then modify it by a constant change. Note that we do not require the frame to come from coordinates. Write
$$ Y_{ki\overline{p}} = (\nabla^h_{e_k}g)(e_i,\overline{e}_p), \ \ \ \ \ r_k=\partial r(e_k) $$
and consider the quantity
\begin{equation*}
{\mathcal U} = \frac{1}{S}\sum_{k,i,p} \lambda_i|Y_{ki\overline{p}}|^2 - |\partial r|^2_g .
\end{equation*}
Since $Sr_k=\partial S(e_k)=\sum_i\lambda_iY_{ki\overline{i}}$ and $\sum_i\lambda_i=S-1$, by expanding the squares we get
\begin{equation} \label{U}
{\mathcal U} = \frac{1}{S} \sum_{k,i,p}\lambda_i|Y_{ki\overline{p}}-r_k\delta_{ip}|^2 + \frac{1}{S}|\partial r|^2_g \geq 0.
\end{equation}
Clearly ${\mathcal U}$ is a globally defined function on $M^n$.

\begin{lemma} \label{lemma10}
There is a constant $C_1>0$ depending only on $h$ and $g_0$, such that for any $g\in {\mathcal H}$ it holds that
\begin{equation} \label{CL}
\Delta_gr \geq {\mathcal U} - C_1\,\tr_gg_0 - \frac{1}{2}|T|^2_g + \frac{1}{S}\big( \Delta_h\log w + \mathrm{div}_h(2\eta +\partial F)\big) .
\end{equation}
Also, we have
\begin{equation} \label{crucial}
\frac{1}{S} |\partial r-\partial \log w-(\eta +\partial F)|^2_h \leq n\,{\mathcal U} .
\end{equation}
\end{lemma}

\begin{proof}
Use the above frame, and choose local holomorphic coordinates with $\frac{\partial}{\partial z_k}=e_k$ at the point. Write the matrices of $g$ and $h$ under the frame $e$. By the formula for the Chern curvature, at the point we have
$$ \partial_k\partial_{\overline{k}}\, g(e_i,\overline{e}_i) = -R_{k\overline{k}i\overline{i}} + \sum_p |Y_{ki\overline{p}}|^2, \ \ \ \ \ \ \partial_k\partial_{\overline{k}} h^{i\overline{i}} = \lambda_i^2R^h_{k\overline{k}i\overline{i}}, $$
while the first order derivatives of the matrix of $h$ are all zero. So
$$ \Delta_gS = -\tr_hRic^{(2)} + \sum_{k,i}\lambda_i^2R^h_{k\overline{k}i\overline{i}} + \sum_{k,i,p}\lambda_i|Y_{ki\overline{p}}|^2 . $$
Here $R^h$ is the Chern curvature of $h$, which is bounded. Since $|e_i|^2_h=\frac{1}{\lambda_i}$, the second term on the right hand side is bounded from below by
$$ -C\sum_{k,i}\frac{\lambda_i^2}{\lambda_k\lambda_i} = -C(S-1)\,\tr_gh . $$
Substituting (\ref{traceRic2}) and using $\Delta_gr=\frac{1}{S}\Delta_gS-|\partial r|^2_g$, we get
$$ \Delta_gr \geq {\mathcal U} - C\,\tr_gh - \frac{C}{S} - \frac{1}{2}|T|^2_g + \frac{1}{S}\big( \Delta_h\log w + \mathrm{div}_h(2\eta +\partial F)\big) . $$
We have $S\,\tr_gh\geq (\tr_hg)(\tr_gh)\geq n^2$, so $\frac{1}{S}\leq \tr_gh$. Since $\tr_gh\leq C\,\tr_gg_0$, (\ref{CL}) is proved.

To prove (\ref{crucial}), we claim that
\begin{equation*}
\sum_p Y_{pi\overline{p}} = \eta_i+\partial_iF+\partial_i\log w .
\end{equation*}
The left hand side is the trace of $\nabla^hg$ with respect to $g$, so it can be computed in local holomorphic coordinates. Let $\Gamma^h$ be the connection coefficients of $\nabla^h$. Since $h$ is balanced, the torsion $1$-form of $h$ vanishes, so $\sum_p(\Gamma^h)^p_{pi} = \sum_p (\Gamma^h)^p_{ip} = \partial_i\log \det (h)$. Therefore the left hand side is equal to
$$ \sum_{p,q}g^{p\overline{q}}\partial_pg_{i\overline{q}} - \sum_p(\Gamma^h)^p_{pi} = \eta_i + \partial_i\log \det (g)-\partial_i\log \det (h) = \eta_i+\partial_iF+\partial_i\log w . $$
So the claim holds. Here the balancedness of $h$ is used again. Now write $\alpha =\partial r-\partial \log w-(\eta +\partial F)$. By the claim and the Cauchy-Schwarz inequality, we have
$$ |\alpha |^2_h = \sum_i\lambda_i|\alpha_i|^2 = \sum_i \lambda_i\Big| \sum_p (Y_{pi\overline{p}}-r_p\delta_{ip})\Big|^2 \leq n\sum_{i,p}\lambda_i|Y_{pi\overline{p}}-r_p\delta_{ip}|^2 . $$
Dividing both sides by $S$ and using (\ref{U}), we get (\ref{crucial}).
\end{proof}

\subsection{The energy and the moment}

Recall that $\psi (r)=1-\frac{\kappa}{1+r}$. Let us write
\begin{equation} \label{psi1}
\psi_1(r)=\psi (r)+\psi'(r) = 1-\frac{\kappa r}{(1+r)^2} .
\end{equation}
For $g\in {\mathcal H}$, $\mu=w\,\omega_h^n$, and any smooth real function $\xi$ on $M^n$, we define
\begin{eqnarray}
{\mathcal E}(g,w) & = & \int v\,\psi'(r)\big\{ S|\partial r|^2_g - |\partial r|^2_h + |\partial r-\partial \log w|^2_h\big\} , \label{energy}\\
{\mathcal M}(g,w;\xi ) & = & \int \psi_1(r)\, (\partial v,\partial \xi )_h . \label{moment}
\end{eqnarray}
We will call ${\mathcal E}$ the {\em energy} and ${\mathcal M}$ the {\em moment} against $\xi$. The energy is nonnegative. In fact, under an $h$-unitary frame which diagonalizes $g$, we have
\begin{equation} \label{weight}
S|\alpha|^2_g-|\alpha|^2_h = \sum_i \Big( \frac{S}{\lambda_i}-1\Big) |\alpha_i|^2 \geq \frac{1}{S-1}|\alpha|^2_h,
\end{equation}
as $S-\lambda_i\geq 1$ and $\lambda_i\leq S-1$. Also, since $\partial v=v(\partial \log w-\partial r)$, the last term in the energy is
\begin{equation} \label{energyv}
\int v\,\psi'(r)|\partial r-\partial \log w|^2_h = 4\int \psi'(r)|\partial \sqrt{v}\,|^2_h .
\end{equation}
So the energy controls the derivatives of both $r$ and $v$, though the weight in (\ref{weight}) could be very small when $S$ is large.

The reason for introducing these two quantities is the following. By (\ref{parts1}) with $\alpha =\psi (r)\partial r$, we have
\begin{equation} \label{commonterm}
\int w\psi \,(\eta +\partial F ,\partial r)_g = \int w\big( \psi \Delta_gr+\psi'|\partial r|^2_g\big) .
\end{equation}
Let us plug (\ref{CL}) into the right hand side, and integrate by parts for the terms with $\Delta_h\log w$ and $\mathrm{div}_h(2\eta +\partial F)$, using (\ref{partsh}). Since $w\psi \frac{1}{S}=v\psi$, what appears is the form
\begin{equation} \label{alpha}
\partial (v\psi ) = v\alpha , \ \ \ \ \ \alpha = \psi \,\partial \log w+(\psi'-\psi )\,\partial r .
\end{equation}
The terms with $\psi'|\partial r|^2_g$ and $\Delta_h\log w$ then combine into the energy minus the moment against $\log w$:
\begin{equation*}
\int w\psi'|\partial r|^2_g - \int v(\alpha ,\partial \log w)_h = {\mathcal E}(g,w)-{\mathcal M}(g,w;\log w) .
\end{equation*}
This identity can be verified directly. Since $vS=w$ and $\partial v=v(\partial \log w-\partial r)$, we have
\begin{eqnarray*}
{\mathcal E}(g,w) & = & \int w\psi'|\partial r|^2_g + \int v\psi'\big( |\partial \log w|^2_h-2(\partial r,\partial \log w)_h\big) , \\
{\mathcal M}(g,w;\log w) & = & \int v(\psi +\psi')\big( |\partial \log w|^2_h - (\partial r,\partial \log w)_h\big) ,
\end{eqnarray*}
and the identity follows by taking the difference of the two. So by (\ref{commonterm}) and (\ref{CL}) we conclude that
\begin{eqnarray}
\int w\psi\, (\eta +\partial F ,\partial r)_g & \geq & {\mathcal E}(g,w)-{\mathcal M}(g,w;\log w) + \int w\psi \Big( {\mathcal U}-C_1\,\tr_gg_0-\frac{1}{2}|T|^2_g\Big) \nonumber \\
& & -\int v(\alpha ,2\eta +\partial F)_h . \label{lower}
\end{eqnarray}

\subsection{Variation along the perturbed flow}

The mixed term on the left hand side of (\ref{lower}) has no definite sign and does not occur in the variation formula (\ref{entropy}) for the twisted flow. This is the reason for introducing the perturbation in (\ref{flow}). Its contribution to the first variation of $E_{\mu}$ is precisely $\epsilon$ times the left hand side of (\ref{lower}), up to a term bounded in absolute value by a constant times $\epsilon{\mathcal D}(g,w)$ (see (\ref{pert}) and (\ref{est1}) below).

\begin{proposition} \label{prop4}
Let
\begin{equation*}
\epsilon_0=\frac{1}{4\big( 1+\sqrt{2}+\sqrt{6(2n+1)}+3n(2n+1)\big) }, \ \ \ \ \ C_w=8(2n+1)\int w|\partial \log w|^2_h .
\end{equation*}
Then along the flow (\ref{flow}) with $0<\epsilon \leq \epsilon_0$ it holds that
\begin{equation} \label{mixedentropy}
\frac{d}{dt}E_{\mu}(g) \geq \frac{1}{2}{\mathcal D}(g,w)+\epsilon \big( {\mathcal E}(g,w)-{\mathcal M}(g,w;\log w)\big) - C_1\epsilon \int w\,\tr_gg_0 - C_w\epsilon^2 .
\end{equation}
Here the constants $C_1$ and $\epsilon_0$ are independent of $w$.
\end{proposition}

\begin{proof}
By (\ref{flowcoord}), (\ref{parts1}) and (\ref{parts2}), the perturbation term in the flow contributes
$$ \epsilon \int w\,\big( 2c\tilde{\eta}+\partial \Phi (S), \,\eta +\partial F\big)_g $$
to the derivative of $E_{\mu}$. Since $\partial \Phi (S)=c\,\partial S=\psi \,\partial r$, by the computation in Lemma \ref{lemma13} we get
\begin{equation} \label{pert}
\frac{d}{dt}E_{\mu}(g) = {\mathcal D}(g,w)+2\epsilon \int w\,(\eta +\partial F ,c\tilde{\eta})_g+\epsilon \int w\psi \,(\eta +\partial F ,\partial r)_g .
\end{equation}
The last term can be estimated by (\ref{lower}). We just need to show that all the remaining terms can be absorbed. Write ${\mathcal D}={\mathcal D}(g,w)$ and
$$ I_1=\int w\,{\mathcal U}, \ \ \ \ \ \ I_2=\int v|\partial \log w|^2_h . $$
Note that for any $(1,0)$-form $\beta$ we have $\frac{1}{S}|\beta|^2_h\leq |\beta|^2_g$, hence $\int v|\beta|^2_h\leq \int w|\beta|^2_g$.

First, under a $g$-unitary frame which diagonalizes $h$, we have $\tilde{\eta}_i=\sum_p\lambda_pT^p_{pi}$. Since $c^2\sum_p\lambda_p^2\leq 1$, we get $|c\tilde{\eta}|^2_g\leq |T|^2_g$. Therefore
\begin{equation} \label{est1}
2\Big| \int w(\eta +\partial F ,c\tilde{\eta})_g\Big| \leq 2\Big( \int w|\eta +\partial F|^2_g\Big)^{\frac{1}{2}} \Big( \int w|T|^2_g\Big)^{\frac{1}{2}} \leq \sqrt{2}\,{\mathcal D} .
\end{equation}
Secondly, since $2\eta +\partial F$ is the sum of $\eta +\partial F$ and $\eta$, and $|\eta|^2_g\leq n|T|^2_g$, we have
\begin{equation} \label{est2}
\int v|2\eta +\partial F|^2_h \leq (2n+1) \Big( \int w|\eta +\partial F|^2_g+\frac{1}{2n}\int w|\eta |^2_g\Big) \leq (2n+1)\,{\mathcal D} .
\end{equation}
Thirdly, by (\ref{crucial}) we have $\int v|\partial r-\partial \log w-(\eta +\partial F)|^2_h\leq nI_1$, hence $\int v|\partial r|^2_h\leq 3(nI_1+{\mathcal D}+I_2)$. Since $|\psi|\leq 1$ and $|\psi'-\psi|\leq 1$, the form $\alpha$ in (\ref{alpha}) satisfies
\begin{equation} \label{est3}
\int v|\alpha|^2_h \leq 2I_2+6(nI_1+{\mathcal D}+I_2) = 6nI_1+6{\mathcal D}+8I_2 .
\end{equation}
Since $\frac{1}{2}\leq \psi \leq 1$, we have $\int w\psi \,{\mathcal U}\geq \frac{1}{2}I_1$ and $\frac{1}{2}\int w\psi |T|^2_g\leq {\mathcal D}$. So by (\ref{lower}), (\ref{est2}), (\ref{est3}) and the Cauchy-Schwarz inequality, we get
\begin{eqnarray*}
\int w\psi \,(\eta +\partial F ,\partial r)_g & \geq & {\mathcal E}(g,w)-{\mathcal M}(g,w;\log w)+\frac{1}{2}I_1-C_1\int w\,\tr_gg_0 \\
& & -\,{\mathcal D}-\sqrt{(2n+1){\mathcal D}}\,\big( \sqrt{6nI_1}+\sqrt{6{\mathcal D}}+\sqrt{8I_2}\,\big) .
\end{eqnarray*}
Multiply it by $\epsilon$. For the cross terms we use the following two inequalities
\begin{eqnarray*}
\epsilon \sqrt{6n(2n+1){\mathcal D}I_1} & \leq & \frac{\epsilon}{2}I_1+3n(2n+1)\,\epsilon {\mathcal D}, \\
\epsilon \sqrt{8(2n+1){\mathcal D}I_2} & \leq & \frac{1}{4}{\mathcal D}+8(2n+1)\,\epsilon^2I_2 .
\end{eqnarray*}
Note that in the second one the coefficient of $I_2$ is of order $\epsilon^2$. This is important, since $I_2$ depends on $w$. Plugging these and (\ref{est1}) into (\ref{pert}), the coefficient of ${\mathcal D}$ is at least
$$ \frac{3}{4}-\epsilon \big( 1+\sqrt{2}+\sqrt{6(2n+1)}+3n(2n+1)\big) \geq \frac{1}{2} $$
when $\epsilon \leq \epsilon_0$. Since $v\leq w$ we have $8(2n+1)I_2\leq C_w$, and (\ref{mixedentropy}) is proved.
\end{proof}

\begin{remark} \label{remark3}
We explain the choice of $\psi$ here. If we estimate the left hand side of (\ref{lower}) directly by the Cauchy-Schwarz inequality, against the weight $\psi'$ in the energy, then we would end up with the integral of $w(1+r)^2|\eta +\partial F|^2_g$, for which we have no bound. Instead, this term is produced by the variation of the perturbed flow. On the other hand, with $\psi'=\kappa (1+r)^{-2}$ the function $\log (1+r)$, whose derivative is $\kappa^{-\frac{1}{2}}\sqrt{\psi'}$, is unbounded. It will be used to define the cut-off function in \S \ref{sec10}. Also, the function $\psi_1$ in (\ref{psi1}) is close to $1$ when $\kappa$ is small. This will be used in \S \ref{sec9}, where $\psi_1$ is the coefficient of an elliptic equation.
\end{remark}

\vspace{0.3cm}

\section{Approximation at a fixed density}\label{sec8}

The inequality (\ref{mixedentropy}) contains an error term $C_w\epsilon^2$ which depends on $w$. In this section we fix $w$ and let $\epsilon \rightarrow 0$, so that this error disappears. What we get is an estimate in which the only term depending on $w$ is the moment against $\log w$.

First we need to make sense of the moment at the limit metric $\hat{g}_w$, which is only measurable. Let
\begin{equation*}
\psi_2(r)=\int_r^{\infty} e^{-s}\psi_1(s)ds .
\end{equation*}
Since $\psi_2'=-e^{-r}\psi_1$ and $v=we^{-r}$, for smooth $g$ we have
$$ \psi_1(r)\,\partial v = \partial \big( w\psi_2(r)\big) + \big( e^{-r}\psi_1(r)-\psi_2(r)\big) \partial w . $$
Substituting this into (\ref{moment}) and integrating the first term by parts using (\ref{partsh}), we get
\begin{equation} \label{momentparts}
{\mathcal M}(g,w;\xi ) = \int \Big\{ -w\psi_2(r)\Delta_h\xi + \big( e^{-r}\psi_1(r)-\psi_2(r)\big) (\partial w,\partial \xi )_h\Big\} .
\end{equation}
The right hand side involves no derivative of $g$. So for the metric $\hat{g}_w$ in (\ref{ghatw}), we {\em define} ${\mathcal M}_w(\xi )$ to be the right hand side of (\ref{momentparts}), with $r$ replaced by $\hat{r}_w=\log (1+\tr_h\hat{g}_w)$. It is a linear functional in $\xi$ which vanishes on constants.

\begin{lemma} \label{lemma11}
Let $w$ be a smooth positive function with $\int w=1$, and $\xi$ be a smooth real function on $M^n$. Then the following hold:
\begin{enumerate}
\item ${\mathcal M}(g,w;\xi )$ is bounded uniformly for all $g\in {\mathcal H}$, and it converges to ${\mathcal M}_w(\xi )$ when $g$ converges to $\hat{g}_w$ in measure.
\item ${\mathcal M}_{w'}(\xi )$ converges to ${\mathcal M}_w(\xi )$ when $w'$ converges to $w$ smoothly.
\end{enumerate}
\end{lemma}

\begin{proof}
Since $0<\psi_1\leq 1$, we have $0\leq \psi_2(r)\leq e^{-r}\leq 1$ and $0\leq e^{-r}\psi_1(r)\leq 1$ for $r\geq 0$. So part (i) follows from (\ref{momentparts}) and the bounded convergence theorem. By Lemma \ref{lemma9}, we know that $\hat{r}_{w'}$ converges to $\hat{r}_w$ in measure when $w'$ converges to $w$ smoothly, hence part (ii) follows as well.
\end{proof}

\begin{proposition} \label{prop5}
Let $w$ be a smooth positive function on $M^n$ with $\int w=1$. Then there exists a sequence $g_j\in {\mathcal H}$ which converges to $\hat{g}_w$ in measure, such that
\begin{equation*}
{\mathcal D}(g_j,w)\rightarrow 0, \ \ \ \ \ \ \limsup_{j\rightarrow \infty} {\mathcal E}(g_j,w) \leq {\mathcal M}_w(\log w)+2nC_1 .
\end{equation*}
Here $C_1$ is the constant in Lemma \ref{lemma10}, which is independent of $w$. In particular, ${\mathcal M}_w(\log w)\geq -2nC_1$ for any such $w$.
\end{proposition}

\begin{proof}
Write $\mu =w\,\omega_h^n$. Let $0<\epsilon \leq \epsilon_0$. By Lemma \ref{lemma8}, we can choose $\delta =\delta (\epsilon )\in (0,1)$, which goes to zero as $\epsilon \rightarrow 0$, and an initial metric $g(0)\in {\mathcal H}$, such that
$$ g(0)\geq \delta g_0, \ \ \ \ \ \ \sup E_{\mu}-E_{\mu}(g(0)) \leq \epsilon^2\delta . $$
Let $g(t)$ be the solution to (\ref{flow}) on $[0,a_w\delta ]$, and write $\rho (t)=\sup E_{\mu}-E_{\mu}(g(t))\geq 0$. All the estimates below are for $0\leq t\leq a_w\delta$, and we use $o(1)$ to denote quantities which go to zero as $\epsilon \rightarrow 0$ for our fixed $w$, uniformly in $t$.

First we bound the integral of $w\,\tr_gg_0$. By part (v) of Lemma \ref{lemma3}, $\tr_gg_0\leq 2\,\tr_{\hat{g}_w}g_0$ holds outside of a set with $\mu$-measure at most $6\rho (t)$. On this set we use the bound $\tr_gg_0\leq \frac{2n}{\delta}$ in (\ref{Qbound}). So by (\ref{ghatw}) we get
\begin{equation*}
\int w\,\tr_gg_0 \leq 2n+12n\,\frac{\rho (t)}{\delta} .
\end{equation*}

Next we claim that $\rho (t)$ remains small compared with $\delta$. By Lemma \ref{lemma11}, the moments ${\mathcal M}(g(t),w;\log w)$ are bounded by a constant depending only on $w$. Drop the nonnegative terms ${\mathcal D}$ and ${\mathcal E}$ in (\ref{mixedentropy}) and use the above bound on $\int w\,\tr_gg_0$, we get
$$ \rho'(t)\leq C_w\epsilon \Big( 1+\frac{\rho (t)}{\delta}\Big) . $$
Since $\rho (0)\leq \epsilon^2\delta$ and $t\leq a_w\delta$, by integrating this inequality we get $1+\frac{\rho (t)}{\delta}\leq (1+\epsilon^2)e^{C_wa_w\epsilon}$. Hence $\frac{\rho (t)}{\delta}=o(1)$, and
\begin{equation} \label{Qo1}
\int w\,\tr_gg_0\leq 2n+o(1), \ \ \ \ \ \ {\mathcal M}(g(t),w;\log w)={\mathcal M}_w(\log w)+o(1) .
\end{equation}
Here the second part holds because for any sequence of $\epsilon \rightarrow 0$ and any choice of $t$ for each $\epsilon$, the resulting metrics form a maximizing sequence of $E_{\mu}$, so we can apply part (iv) of Lemma \ref{lemma3} and Lemma \ref{lemma11}.

Now we integrate (\ref{mixedentropy}) over $[0,a_w\delta ]$, and divide it by $\epsilon a_w\delta$. The change of $E_{\mu}$ is at most $\rho (0)\leq \epsilon^2\delta$. So by (\ref{Qo1}) we get
$$ \frac{1}{a_w\delta}\int_0^{a_w\delta} \Big( \frac{1}{2\epsilon}{\mathcal D}(g(t),w)+{\mathcal E}(g(t),w)\Big) dt \leq {\mathcal M}_w(\log w)+2nC_1+\frac{\epsilon}{a_w}+C_w\epsilon +o(1) . $$
For each $\epsilon$, let $g_{\epsilon}$ be the metric $g(t)$ at a time when the integrand is no more than its average. Since $w$ is fixed, the last three terms on the right hand side go to zero as $\epsilon \rightarrow 0$. As both ${\mathcal D}$ and ${\mathcal E}$ are nonnegative, we get the desired estimates on ${\mathcal D}$ and ${\mathcal E}$ for $g_{\epsilon}$. Since $E_{\mu}(g_{\epsilon})\rightarrow \sup E_{\mu}$, we also know that $g_{\epsilon}$ converges to $\hat{g}_w$ in measure. Finally, since ${\mathcal E}\geq 0$, the estimate on ${\mathcal E}$ implies that ${\mathcal M}_w(\log w)\geq -2nC_1$.
\end{proof}

We remark that the constant $a_w$ may go to zero when $w$ varies. This causes no problem for us, since in the above argument $\epsilon$ goes to zero for each fixed $w$.

\vspace{0.3cm}

\section{The choice of the densities}\label{sec9}

By Proposition \ref{prop5}, in order to bound the energy we need to control ${\mathcal M}_w(\log w)$ from above. If there were a smooth positive $w$ satisfying ${\mathcal M}_w(\xi )=0$ for all $\xi$, then we would be done. Instead of solving this equation directly, we will solve it in finite-dimensional spaces, with an additional term on the right hand side whose role is to prevent the limit of $v=w/S$ from being zero. The main result of this section is the following. Recall that $\int S=2$ for any $g\in {\mathcal H}$.

\begin{proposition} \label{prop6}
Fix $1<q<\frac{2n}{2n-1}$. When the constant $\kappa$ in (\ref{psi}) is sufficiently small, there exist a sequence of smooth positive functions $w_j$ with $\int w_j=1$, a sequence of metrics $g_j\in {\mathcal H}$, and a constant $c_0$ with
\begin{equation} \label{c0}
\frac{1}{16}\leq c_0\leq 1,
\end{equation}
such that for $S_j=1+\tr_hg_j$ and $v_j=w_j/S_j$ the following hold:
\begin{enumerate}
\item The energy ${\mathcal E}(g_j,w_j)$ and the norm $\| v_j\|_{W^{1,q}}$ are uniformly bounded, and $v_j\rightarrow c_0$ in $L^1$.
\item $\int |T(g_j)|^2_{g_j}\rightarrow 0$, and $\,\omega_{g_j}^n/(Vw_j\,\omega_h^n)\rightarrow 1$ in measure.
\end{enumerate}
\end{proposition}

Here $\| \cdot \|_{W^{1,q}}$ is the Sobolev norm with respect to the fixed metric $h$. The proof of Proposition \ref{prop6} will occupy the rest of this section.

\subsection{An elliptic estimate}

Let $b$ be a real measurable function on $M^n$. We will need the following estimate for the second order elliptic operator in divergence form with coefficient $b$, when $b$ is close to $1$ but has no regularity. For $1<q<\infty$, let $q'=\frac{q}{q-1}$, and denote by $W^{-1,q}$ the dual space of $W^{1,q'}$.

\begin{lemma} \label{lemma12}
Given $1<q<\infty$, there exist positive constants $\kappa_q$ and $C_q$ such that, for any real measurable function $b$ with $|b-1|\leq \kappa_q$ almost everywhere, the operator
$$ L_b: \ W^{1,q}\rightarrow W^{-1,q}, \ \ \ \ \ \ (L_bv)(\xi ) = \int b\,(\partial v,\partial \xi )_h \ \ \ \ (\xi \in W^{1,q'}) $$
is an isomorphism from the space of functions in $W^{1,q}$ with zero average onto the space of functionals in $W^{-1,q}$ vanishing on constants, and the norm of its inverse is at most $C_q$.
\end{lemma}

\begin{proof}
First consider the case $b=1$. Then $L_1$ is the weak form of $-\Delta_h$, up to the volume density, whose coefficients are smooth. We claim that
\begin{equation} \label{W1q}
\| v\|_{W^{1,q}}\leq C\| L_1v\|_{W^{-1,q}}, \ \ \ \ \mbox{if} \ \int v=0.
\end{equation}
For an operator $L=-\sum \partial_i(a_{ij}\partial_j)$ on ${\mathbb R}^{2n}$ with a constant positive definite matrix $(a_{ij})$, any element in $W^{-1,q}$ can be written as $f_0+\sum_i\partial_if_i$ with $f_0,f_i\in L^q$, so solving $(1+L)v=f$ and taking the first order derivatives of $v$ lead to Fourier multipliers of the form $P(\xi )/(1+\sum a_{ij}\xi_i\xi_j)$, where $P$ is a monomial of degree at most $2$. By the multiplier theorem \cite[Chapter IV, \S 3]{Stein}, we get $\| v\|_{W^{1,q}}\leq C\| (1+L)v\|_{W^{-1,q}}$. Freezing the coefficients of $L_1$ on sufficiently small balls and using a partition of unity, where the commutators with the cut-off functions are bounded by $C\| v\|_{L^q}$ after integration by parts, we get
$$ \| v\|_{W^{1,q}}\leq C\big( \| L_1v\|_{W^{-1,q}} + \| v\|_{L^q}\big) $$
on $M^n$. If (\ref{W1q}) does not hold, then there are $v_j$ with zero average and $\| v_j\|_{W^{1,q}}=1$, such that $L_1v_j\rightarrow 0$ in $W^{-1,q}$. A subsequence of $v_j$ converges weakly in $W^{1,q}$ and strongly in $L^q$ to a solution $v$ of $L_1v=0$, which is smooth by elliptic regularity, hence is a constant since $M^n$ is connected. As its average is zero, we get $v=0$, which contradicts the above inequality for $v_j$ when $j$ is large.

By (\ref{W1q}), $L_1$ is injective on functions with zero average and has closed range. If $\xi \in W^{1,q'}$ is annihilated by the range of $L_1$, then $\xi$ satisfies the same homogeneous equation, thus is a constant. So by duality the range consists of all the functionals in $W^{-1,q}$ which vanish on constants, and the lemma holds for $b=1$. In the general case, by H\"older's inequality the norm of $L_b-L_1$ is at most $C\kappa_q$. So when $\kappa_q$ is sufficiently small, $L_b=L_1(I+L_1^{-1}(L_b-L_1))$ is invertible by the Neumann series, and the norm of the inverse is at most twice that of $L_1^{-1}$.
\end{proof}

{\em From now on, we fix $1<q<\frac{2n}{2n-1}$ and fix the constant $\kappa$ in (\ref{psi}) so that $0<\kappa <\frac{1}{2}$ and $\kappa \leq \kappa_q$.} By (\ref{psi1}) we have $1-\kappa \leq \psi_1(r)\leq 1$ for any $r\geq 0$, so Lemma \ref{lemma12} can be applied to the coefficient $\psi_1(r)$, where $r$ is any nonnegative measurable function.

\subsection{Solving the equation in finite-dimensional spaces}

For a nonnegative measurable function $w$ on $M^n$, let
\begin{equation*}
\sigma (w)=\max \Big\{ \frac{1}{8}-\int \min \{ w,1\} , \, 0\Big\} .
\end{equation*}
Roughly speaking, for $w$ with $\int w=1$, the number $\sigma (w)$ is non-zero only when most of the mass of $w$ is concentrated on a set with small measure.

Let ${\mathcal V}_1\subset {\mathcal V}_2\subset \cdots$ be finite-dimensional spaces of smooth real functions on $M^n$ with zero average, such that $\bigcup_j{\mathcal V}_j$ is dense in the space of $C^2$ functions with zero average. On ${\mathcal V}_j$ we use the norm given by $\| f\|^2=\int |\partial f|^2_h$. For $f\in {\mathcal V}_j$, let $w=e^f/\!\int e^f$, so that $\int w=1$ and $\log w-f$ is a constant. We claim that there exists $f_j\in {\mathcal V}_j$ such that the corresponding function $w_j$ satisfies
\begin{equation} \label{Galerkin}
{\mathcal M}_{w_j}(\xi )+\frac{1}{j}\int (\partial f_j,\partial \xi )_h = \sigma (w_j)\int (1-w_j)\,\xi , \ \ \ \ \ \ \forall \ \xi \in {\mathcal V}_j.
\end{equation}

To prove the claim, for $f\in {\mathcal V}_j$ let $N(f)\in {\mathcal V}_j$ be the element whose inner product with any $\xi \in {\mathcal V}_j$, with respect to the above norm, is the difference of the two sides in (\ref{Galerkin}), with $w_j$ and $f_j$ replaced by $w$ and $f$. By Lemma \ref{lemma11}, $N:{\mathcal V}_j\rightarrow {\mathcal V}_j$ is a continuous map. Since ${\mathcal M}_w$ vanishes on constants and $\int (1-w)=0$, we can replace $f$ by $\log w$ when computing $(N(f),f)$, and by Proposition \ref{prop5} we get
$$ (N(f),f) = {\mathcal M}_w(\log w)+\frac{1}{j}\| f\|^2+\sigma (w)\int (w-1)\log w \, \geq \, -2nC_1+\frac{1}{j}\| f\|^2 . $$
Here we used the fact that $(w-1)\log w\geq 0$. Choose a constant $c>0$ with $c^2>2nC_1j$. Then $(N(f),f)>0$ when $\| f\| =c$. If $N$ has no zero in the closed ball of radius $c$, then $f\mapsto -c\frac{N(f)}{\| N(f)\| }$ is a continuous map from the ball into itself. By Brouwer's fixed point theorem it has a fixed point $f$, which satisfies $\| f\| =c$ and $(N(f),f)=-c\| N(f)\| <0$, a contradiction. So the claim is proved.

\subsection{The choice of the metrics}

Let $f_j$ and $w_j$ be as above. Taking $\xi =f_j$ in (\ref{Galerkin}), we get
\begin{equation} \label{exact}
{\mathcal M}_{w_j}(\log w_j) = -\frac{1}{j}\| f_j\|^2-\sigma (w_j)\int (w_j-1)\log w_j .
\end{equation}
For each $j$, we apply Proposition \ref{prop5} to the density $w_j$, and take $g_j\in {\mathcal H}$ to be an element in the resulting sequence which is sufficiently far out. Then we may assume that the following hold:
\begin{eqnarray}
&& {\mathcal E}(g_j,w_j)\leq {\mathcal M}_{w_j}(\log w_j)+2nC_1+\frac{1}{j}, \ \ \ \ \ {\mathcal D}(g_j,w_j)\leq \frac{1}{2j}\min_Mw_j , \label{choice1}\\
&& |{\mathcal M}(g_j,w_j;\xi )-{\mathcal M}_{w_j}(\xi )|\leq \frac{1}{j}\| \xi \| , \ \ \ \ \forall \ \xi \in {\mathcal V}_j, \label{choice2}\\
&& \Big| \frac{\omega_{g_j}^n}{Vw_j\,\omega_h^n}-1\Big| \leq \frac{1}{j} \ \ \ \mbox{outside of a set with measure less than} \ \frac{1}{j} . \nonumber
\end{eqnarray}
Here (\ref{choice2}) is by part (i) of Lemma \ref{lemma11}, applied to a basis of ${\mathcal V}_j$, while the last one is due to (\ref{ghatw}) and the convergence in measure. Since $w_j\geq \min_M w_j$, the second part of (\ref{choice1}) gives us $\int |T(g_j)|^2_{g_j}\leq \frac{1}{j}$. So part (ii) of Proposition \ref{prop6} holds. Also, combining (\ref{exact}) with the first part of (\ref{choice1}) we get
\begin{equation} \label{bound}
{\mathcal E}(g_j,w_j)+\sigma (w_j)\int (w_j-1)\log w_j+\frac{1}{j}\| f_j\|^2 \leq 2nC_1+1 .
\end{equation}
All three terms on the left hand side are nonnegative. Note that we used the exact identity (\ref{exact}) here, so there is no approximation error to take care of. We will use (\ref{choice2}) only when $\xi$ is fixed.

Let us write $S_j=1+\tr_hg_j$, $r_j=\log S_j$ and $v_j=w_j/S_j$. We have $S_j\geq 1$, $\int S_j=2$ and $\int v_j\leq \int w_j=1$.

\subsection{The limits of $v_j$, $r_j$ and $w_j$}

{\em The functions $v_j$.} By (\ref{energyv}) and (\ref{bound}) we have
$$ \int \frac{|\partial \sqrt{v_j}\,|^2_h}{(1+r_j)^2}\leq \frac{1}{4\kappa}{\mathcal E}(g_j,w_j)\leq C . $$
On the other hand, for any $m>0$ the integral of $(1+r_j)^m$ is uniformly bounded, as $(1+r)^m\leq C_me^r$ for $r\geq 0$ and $\int e^{r_j}=2$. So by H\"older's inequality, $\sqrt{v_j}$ is bounded in $W^{1,p}$ for any $1<p<2$. Since $q<\frac{2n}{2n-1}$, we can choose $p$ such that
$$ \frac{4nq}{2n+q}<p<2 . $$
Let $p'=\frac{p}{p-1}$ and $p^{\ast}=\frac{2np}{2n-p}$ be the Sobolev exponent. Then $\frac{1}{p}+\frac{1}{p^{\ast}}=\frac{2}{p}-\frac{1}{2n}<\frac{1}{q}<1$. In particular $p'<p^{\ast}$. Since $\partial v_j=2\sqrt{v_j}\,\partial \sqrt{v_j}$, by the Sobolev inequality and H\"older's inequality we know that $v_j$ is bounded in $W^{1,q}$. Passing to a subsequence, we may assume that there is a nonnegative function $v\in W^{1,q}$ such that
\begin{equation} \label{vlimit}
v_j\rightharpoonup v \ \mbox{weakly in} \ W^{1,q}, \ \ \ \ v_j\rightarrow v \ \mbox{in} \ L^1 \ \mbox{and almost everywhere}, \ \ \ \ \sqrt{v_j}\rightarrow \sqrt{v} \ \mbox{in} \ L^{p'} .
\end{equation}
Let us write $Z=\{ v=0\} \subseteq M$.

\vsv

{\em The functions $r_j$.} We claim that after passing to a subsequence, $r_j$ converges almost everywhere on $M\setminus Z$ to a finite function $r$. For any $s>0$ and any integer $K\geq 1$, by (\ref{weight}) and the first part of the energy we have
$$ \int_{\{ v_j\geq s, \ r_j\leq K\} } |\partial r_j|^2_h\leq \frac{(e^K-1)(1+K)^2}{\kappa s}\,{\mathcal E}(g_j,w_j)\leq C_{s,K} . $$
Let $\chi_s$ be a smooth function on $[0,\infty )$ which is $0$ on $[0,s]$ and $1$ on $[2s,\infty )$. By the above inequality, the functions $\chi_s(v_j)\min \{ r_j,K\}$ are bounded in $W^{1,q}$ for any fixed $s$ and $K$. So by passing to a subsequence, we may assume that they converge almost everywhere for all $s=\frac{1}{m}$, $m=1,2,\ldots$, and all $K$. At almost every point with $v>0$, choose $s=\frac{1}{m}<\frac{v}{2}$. Then $\chi_s(v_j)=1$ for $j$ large, so $\min \{ r_j,K\}$ converges for all $K$. Namely, $r_j$ converges to a limit $r\in [0,\infty ]$. Since the measure of the set $\{ r_j>K\}$ is at most $2e^{-K}$, the limit is finite almost everywhere, and the claim is proved.

\vsv

{\em The functions $w_j$.} Let $w$ be the function which is equal to $ve^r$ on $M\setminus Z$, and is equal to $0$ on $Z$. We claim that $w_j$ converges to $w$ in measure on $M^n$. On $M\setminus Z$ this is clear since $w_j=v_je^{r_j}$. On $Z$, for any $s,K>0$, the set where $w_j>s$ is contained in the union of the sets $\{ v_j>\frac{s}{K}\}$ and $\{ S_j>K\}$, where the latter has measure at most $\frac{2}{K}$. Since $v_j\rightarrow 0$ on $Z$, letting $j\rightarrow \infty$ and then $K\rightarrow \infty$, we see that $w_j\rightarrow 0$ in measure on $Z$. So the claim holds. As a consequence, we have
\begin{equation*}
\int w\leq 1, \ \ \ \ \ \ \sigma (w_j)\rightarrow \sigma (w) .
\end{equation*}

\subsection{The limiting equation}

Let $b$ be the function which is equal to $\psi_1(r)$ on $M\setminus Z$, and is equal to $1$ on $Z$. Then $|b-1|\leq \kappa$. We claim that $v$ satisfies the equation
\begin{equation} \label{weak}
\int b\,(\partial v,\partial \xi )_h = \sigma (w)\int (1-w)\,\xi
\end{equation}
for any smooth real function $\xi$.

First let us show that $\psi_1(r_j)\partial v_j$ converges weakly to $b\,\partial v$ in $L^q$. On $M\setminus Z$, $\psi_1(r_j)$ is bounded and converges almost everywhere to $b$, while $\partial v_j$ converges weakly to $\partial v$ in $L^q$, so the convergence holds there. On $Z$, we do not know whether $r_j$ converges. However, by (\ref{vlimit}) we have
$$ \int_Z|\partial v_j|_h\leq 2\,\| \partial \sqrt{v_j}\, \|_{L^p}\Big( \int_Z (\sqrt{v_j}\,)^{p'}\Big)^{\frac{1}{p'}}\longrightarrow 0 . $$
So $\psi_1(r_j)\partial v_j\rightarrow 0$ in $L^1$ on $Z$. Since it is bounded in $L^q$, it converges to $0$ weakly in $L^q$ on $Z$. As $\partial v=0$ almost everywhere on $Z=\{ v=0\}$, the weak convergence is proved. Therefore for any fixed $\xi \in \bigcup_j{\mathcal V}_j$, by (\ref{moment}) and (\ref{choice2}) the moment ${\mathcal M}_{w_j}(\xi )$ converges to the left hand side of (\ref{weak}).

Next, by (\ref{bound}) the second term on the left hand side of (\ref{Galerkin}) is bounded by $\frac{1}{j}\| f_j\| \,\| \xi \| \leq \frac{C}{\sqrt{j}}\| \xi \|$, hence goes to zero. For the right hand side of (\ref{Galerkin}), if $\sigma (w)=0$ then it goes to zero since $\int |1-w_j|\leq 2$. If $\sigma (w)>0$, then for $j$ large we have $\sigma (w_j)\geq \frac{1}{2}\sigma (w)$, so for any $K>2$ by (\ref{bound}) we get
$$ \int_{\{ w_j>K\} }w_j\leq \frac{2}{\log K}\int (w_j-1)\log w_j\leq \frac{4(2nC_1+1)}{\sigma (w)\log K} . $$
So $w_j$ are uniformly integrable and $w_j\rightarrow w$ in $L^1$. In particular, $\int w=1$ in this case. Thus in both cases (\ref{weak}) holds for any $\xi \in \bigcup_j{\mathcal V}_j$. It also holds for constants, hence by approximation in $C^2$ for any smooth function $\xi$.

\subsection{The limit of $v_j$ is a positive constant}

\begin{proof}[{\bf Proof of Proposition \ref{prop6}.}]
By what we have proved, it remains to show that $v$ is a constant satisfying (\ref{c0}). First we claim that $\sigma (w)=0$. Assume the contrary that $\sigma (w)>0$, so $\int w=1$. Formally, if we could take $\xi =\frac{1}{v}$ in (\ref{weak}), then the left hand side would be non-positive, and we would get
$$ \int \frac{1}{v}\leq \int \frac{w}{v}\leq \int e^r\leq 2, $$
which prevents $v$ from being too small. Since $v$ is only known to be in $W^{1,q}$ with $q<2$, we need an approximation argument to justify this.

Take smooth functions $k_{\ell}$ with $\int k_{\ell}=0$ which converge to $1-w$ in $L^1$. Since $q'>2n$, $W^{1,q'}$ is contained in $C^0$, so $k_{\ell}$ converges to $1-w$ in $W^{-1,q}$ as well. By the Lax-Milgram theorem, there is a function $v_{(\ell )}\in W^{1,2}$ with $\int v_{(\ell )}=\int v$ such that
\begin{equation} \label{approx}
\int b\,(\partial v_{(\ell )},\partial \xi )_h=\sigma (w)\int k_{\ell}\,\xi , \ \ \ \ \ \forall \ \xi \in W^{1,2} .
\end{equation}
Note that the coefficient $b$ here is the same as in (\ref{weak}). By density, (\ref{weak}) holds for any $\xi \in W^{1,q'}$. So by applying Lemma \ref{lemma12} to $v_{(\ell )}-v$ we get
$$ \| v_{(\ell )}-v\|_{W^{1,q}}\leq C_q\,\sigma (w)\| k_{\ell}-(1-w)\|_{W^{-1,q}}\longrightarrow 0 . $$
Passing to a subsequence, we may assume that $v_{(\ell )}\rightarrow v$ almost everywhere. Now let $s>0$ be a constant. Write $x_+=\max \{ x,0\}$. Since $x\mapsto (s+x_+)^{-1}$ is a bounded Lipschitz function, we can take $\xi =(s+(v_{(\ell )})_+)^{-1}$ in (\ref{approx}) and get
$$ \sigma (w)\int \frac{k_{\ell}}{s+(v_{(\ell )})_+} = -\int_{\{ v_{(\ell )}>0\} }\frac{b\,|\partial v_{(\ell )}|^2_h}{(s+v_{(\ell )})^2}\leq 0 . $$
Fix $s$ and let $\ell \rightarrow \infty$. Since $k_{\ell}\rightarrow 1-w$ in $L^1$ and the function $(s+(v_{(\ell )})_+)^{-1}$ is bounded by $\frac{1}{s}$, the limit of the left hand side is $\sigma (w)\int \frac{1-w}{s+v}$. So we get
$$ \int \frac{1}{s+v}\leq \int \frac{w}{s+v}\leq \int_{M\setminus Z}e^r\leq 2 . $$
Here we used the fact that $w=0$ on $Z$ and $w=ve^r$ on $M\setminus Z$, and the last inequality is by Fatou's lemma applied to $S_j=e^{r_j}$. Letting $s\rightarrow 0$, we get $\int \frac{1}{v}\leq 2$. In particular, the set where $v<\frac{1}{4}$ has measure at most $\frac{1}{2}$. On the complement of this set we have $w\geq v\geq \frac{1}{4}$, so $\int \min \{ w,1\} \geq \frac{1}{2}\cdot \frac{1}{4}=\frac{1}{8}$. This means that $\sigma (w)=0$, which is a contradiction. So the claim is proved.

Now (\ref{weak}) becomes $L_bv=0$, hence $v$ is equal to a constant $c_0$ by Lemma \ref{lemma12}. Since $\sigma (w)=0$ we have $\int \min \{ w,1\} \geq \frac{1}{8}$. If $c_0=0$, then $Z=M$ and $w=0$ almost everywhere, a contradiction. So $c_0>0$ and $w=c_0e^r$ almost everywhere. Therefore
$$ \frac{1}{8}\leq \int \min \{ w,1\} \leq \int w=c_0\int e^r\leq 2c_0, $$
hence $c_0\geq \frac{1}{16}$. Since $\int v_j\leq 1$, we also have $c_0\leq 1$. By (\ref{bound}) and (\ref{vlimit}), part (i) of the proposition holds, and the proof is completed.
\end{proof}

\vspace{0.3cm}

\section{The closed positive current and the proof of the main theorem}\label{sec10}

In this section we finish the proof of Theorem \ref{thm2} and Theorem \ref{thm1}. Let $w_j$, $g_j$ and $c_0$ be as in Proposition \ref{prop6}, and write $S_j=1+\tr_hg_j$, $r_j=\log S_j$, $v_j=w_j/S_j$ as before.

\subsection{The truncated metrics}

We will use two cut-off functions. The first one is to stay on the set where $v_j$ is bounded from below, and the second one is to keep $S_j$ bounded. Let $\chi_1$, $\chi_2$ be smooth functions on $[0,\infty )$ with values in $[0,1]$, such that
$$ \chi_1(x)=\left\{ \begin{array}{ll} 0, & x\leq \frac{1}{2}c_0, \\ 1, & x\geq \frac{3}{4}c_0, \end{array} \right. \ \ \ \ \ \ \ \ \chi_2(x)=\left\{ \begin{array}{ll} 1, & x\leq 1, \\ 0, & x\geq 2 . \end{array} \right. $$
For each integer $N\geq 1$, consider the semi-positive $(1,1)$-form
\begin{equation} \label{PjN}
P_{j,N} = \chi_1(v_j)\,\chi_2\Big( \frac{\log (1+r_j)}{N}\Big) \,\omega_{g_j} .
\end{equation}
Since the cut-off functions are between $0$ and $1$, by (\ref{mass}) we have
\begin{equation} \label{Pmass}
\int_MP_{j,N}\wedge \omega_h^{n-1}\leq \int_M\omega_{g_j}\wedge \omega_h^{n-1}=\int_M\omega_0\wedge \omega_h^{n-1} .
\end{equation}

\begin{lemma} \label{lemma14}
There exists a constant $C$ independent of $N$ such that for any $N\geq 1$ it holds that
\begin{equation*}
\limsup_{j\rightarrow \infty} \int |\partial P_{j,N}|_h \leq \frac{C}{N} .
\end{equation*}
\end{lemma}

\begin{proof}
There are three terms in $\partial P_{j,N}$, with the derivative falling on $\omega_{g_j}$, on $\chi_1$, or on $\chi_2$. We will see that the first two go to zero for each fixed $N$, while the third one is bounded by $\frac{C}{N}$.

Fix $N$. On the support of $\chi_2$, we have $\log (1+r_j)\leq 2N$, so $S_j$ is bounded by a constant $C_N$, and $g_j\leq C_Nh$. For the first term, by (\ref{Tlower}) we have $|\partial \omega_{g_j}|^2_{g_j}=\frac{1}{2}|T(g_j)|^2_{g_j}$, so its integral is at most
$$ C_N^{3/2}\int |\partial \omega_{g_j}|_{g_j} \leq C_N^{3/2}\Big( \int |T(g_j)|^2_{g_j}\Big)^{\frac{1}{2}}\longrightarrow 0 $$
by part (ii) of Proposition \ref{prop6}. For the second term, let $U_j=\{ \frac{1}{2}c_0\leq v_j\leq \frac{3}{4}c_0\}$, and denote by $|U_j|$ its measure. Since $v_j\rightarrow c_0$ in $L^1$, we have $|U_j|\rightarrow 0$. By H\"older's inequality, the integral of this term is at most
$$ C_N'\int_{U_j}|\partial v_j|_h\leq C_N'\,\| \partial v_j\|_{L^q}\,|U_j|^{1-\frac{1}{q}} \longrightarrow 0, $$
as $v_j$ is bounded in $W^{1,q}$ and $q>1$.

For the third term, we need a bound which does not involve $C_N$. Let $\alpha$ be a $(1,0)$-form. We claim that for any $g\in {\mathcal H}$ it holds at each point that
\begin{equation} \label{wedge}
|\alpha \wedge \omega_g|^2_h\leq e_2(g)\, \big( S|\alpha|^2_g-|\alpha|^2_h\big) ,
\end{equation}
where $e_2(g)$ is given in (\ref{e2}). To see this, take an $h$-unitary frame under which $g$ is diagonal with eigenvalues $\lambda_1, \ldots ,\lambda_n$. Then the left hand side is $\sum_i|\alpha_i|^2\sum_{k\neq i}\lambda_k^2$. For each $i$, write $x=\sum_{k\neq i}\lambda_k$. Then we have $e_2(g)\geq \lambda_ix$ and $\frac{S}{\lambda_i}-1=\frac{1+x}{\lambda_i}$, hence
$$ e_2(g)\Big( \frac{S}{\lambda_i}-1\Big) \geq x(1+x)\geq x^2\geq \sum_{k\neq i}\lambda_k^2 , $$
and (\ref{wedge}) follows from (\ref{weight}).

Now let $\alpha =\frac{1}{1+r_j}\partial r_j$, which is the derivative of $\log (1+r_j)$. The third term is equal to $\frac{1}{N}\chi_1\chi_2'\,\alpha \wedge \omega_{g_j}$, which is supported in $\{ v_j\geq \frac{1}{2}c_0\}$. Since $\psi'(r_j)=\kappa (1+r_j)^{-2}$, by the definition (\ref{energy}) of the energy we have
$$ \int_{\{ v_j\geq \frac{1}{2}c_0\} } \big( S_j|\alpha|^2_{g_j}-|\alpha|^2_h\big) = \int_{\{ v_j\geq \frac{1}{2}c_0\} } \frac{\psi'(r_j)}{\kappa}\big( S_j|\partial r_j|^2_{g_j}-|\partial r_j|^2_h\big) \leq \frac{2}{\kappa c_0}\,{\mathcal E}(g_j,w_j)\leq C . $$
So by (\ref{wedge}), the Cauchy-Schwarz inequality, and (\ref{e2}), the integral of the third term is at most
$$ \frac{C}{N}\Big( \int e_2(g_j)\Big)^{\frac{1}{2}}\Big( \int_{\{ v_j\geq \frac{1}{2}c_0\} }\big( S_j|\alpha|^2_{g_j}-|\alpha|^2_h\big) \Big)^{\frac{1}{2}}\leq \frac{C}{N}, $$
where the constants are independent of $j$ and $N$. This completes the proof of the lemma.
\end{proof}

\subsection{The limit current}

\begin{proof}[{\bf Proof of part (ii) of Theorem \ref{thm2}.}]
By Lemma \ref{lemma14}, we can choose $j(1)<j(2)<\cdots$ with $j(N)\geq N$, such that
$$ \int |\partial P_{j(N),N}|_h\leq \frac{C+1}{N} . $$
Since $P_{j,N}$ is real, the same estimate holds for $\dbar P_{j(N),N}$. By (\ref{Pmass}), the masses of $P_{j(N),N}$ are bounded, so a subsequence of $P_{j(N),N}$ converges weakly to a positive $(1,1)$-current $P$ as $N\rightarrow \infty$. The above estimate gives $dP=0$, and (\ref{Pmass}) gives the first inequality in part (ii) of the theorem. It remains to show that
\begin{equation} \label{detP}
\frac{(P_{ac})^n}{\omega_h^n} \geq Vc_0
\end{equation}
almost everywhere, as $c_0\geq \frac{1}{16}$ by (\ref{c0}).

Write $j=j(N)$. We know that $v_j\rightarrow c_0$ in measure, while the set where $\log (1+r_j)>N$ has measure at most $2\exp (1-e^N)$, as $\int e^{r_j}=2$. So both cut-off functions in (\ref{PjN}) converge to $1$ in measure. Since $w_j=v_jS_j$, we have
$$ \frac{(P_{j,N})^n}{\omega_h^n} = \Big( \chi_1(v_j)\,\chi_2\Big( \frac{\log (1+r_j)}{N}\Big) \Big)^n\, \frac{\omega_{g_j}^n}{Vw_j\,\omega_h^n}\, Vv_jS_j . $$
By part (ii) of Proposition \ref{prop6}, $\omega_{g_j}^n/(Vw_j\,\omega_h^n)$ converges to $1$ in measure. Since $S_j\geq 1$, after passing to a subsequence we get
\begin{equation} \label{liminf}
\liminf_{N\rightarrow \infty} \frac{(P_{j(N),N})^n}{\omega_h^n} \geq Vc_0 \ \ \ \mbox{almost everywhere}.
\end{equation}

Next we want to pass this inequality to $P_{ac}$. The determinant is not linear, but we can use the following fact from linear algebra. For any semi-positive Hermitian $n\times n$ matrix $W$, it holds that
\begin{equation} \label{minimax}
\big( \det (W)\big)^{\frac{1}{n}} = \inf \Big\{ \frac{1}{n}\tr(A_0W) \, \Big| \, A_0>0, \ \det (A_0)=1\Big\} .
\end{equation}
Here `$\leq$' is just the arithmetic-geometric mean inequality. When $W>0$, the equality is attained at $A_0=(\det (W))^{\frac{1}{n}}W^{-1}$, and for general $W$ we can apply this to $W+sI$ and let $s\rightarrow 0$.

Fix a local $h$-unitary frame in a coordinate ball, and write $(1,1)$-forms as Hermitian matrices under this frame. Let $A_0$ be a constant positive definite Hermitian matrix with $\det (A_0)=1$. For any nonnegative smooth function $f$ with compact support in the ball, by (\ref{minimax}) we have
$$ \int f\,\frac{1}{n}\tr(A_0P_{j(N),N})\geq \int f\,\Big( \frac{(P_{j(N),N})^n}{\omega_h^n}\Big)^{\frac{1}{n}} . $$
The left hand side is linear in $P_{j(N),N}$, so its limit as $N\rightarrow \infty$ is given by $P$. For the right hand side we apply Fatou's lemma and (\ref{liminf}). So as measures we have $\frac{1}{n}\tr(A_0P)\geq (Vc_0)^{\frac{1}{n}}\omega_h^n$. Comparing the absolutely continuous parts, we get
$$ \frac{1}{n}\tr(A_0P_{ac})\geq (Vc_0)^{\frac{1}{n}} \ \ \ \mbox{almost everywhere}. $$
Let $A_0$ go through a countable dense subset of the set of all positive definite Hermitian matrices with determinant $1$. Outside of a set of measure zero the above inequality holds for all of them, hence for all $A_0$ by continuity. So (\ref{detP}) follows from (\ref{minimax}), and the proof of Theorem \ref{thm2} is completed.
\end{proof}

\subsection{The non-pluripolar mass}

We recall the terminology from \cite{BGL}. A compact complex manifold $M^n$ has the {\em bounded mass property} if for some (hence any) Hermitian metric on $M^n$ with fundamental form $\omega$, the integral $\int_M(\omega +\ddbar f)^n$ is bounded from above for all smooth real functions $f$ with $\omega +\ddbar f\geq 0$ (see the subsection on the bounded mass property in \cite{BGL}). Note that in the literature $\ddbar f$ is often replaced by $dd^cf$, but the two differ only by a positive constant, which can be absorbed into $f$. When $M^n$ has the bounded mass property, for any closed positive $(1,1)$-current $P$ the non-pluripolar product $\langle P^n\rangle$ is well-defined by \cite[Theorem A]{BGL}. The next lemma gives a lower bound for it. We include a proof here for the convenience of the reader.

\begin{lemma} \label{lemma15}
Let $M^n$ be a compact complex manifold with the bounded mass property. Then for any closed positive $(1,1)$-current $P$ on $M^n$, we have $\langle P^n\rangle \geq (P_{ac})^n$ as measures.
\end{lemma}

\begin{proof}
Locally we can write $P=\ddbar f$ where $f$ is plurisubharmonic. Any two such functions differ by a smooth pluriharmonic function. So by using a partition of unity we get a global function $\phi$ on $M^n$, such that $\phi -f$ is smooth for any of the local potentials $f$. Then $\theta =P-\ddbar \phi$ is a smooth closed real $(1,1)$-form, and $\langle P^n\rangle$ is defined as the product of $\theta +\ddbar \phi$ in \cite[Theorem A]{BGL}.

Fix a small coordinate ball with a local potential $f$. On a smaller ball, let $f_{\ell}$ be the standard smoothings of $f$ by convolution, which are smooth plurisubharmonic functions decreasing to $f$ as $\ell \rightarrow \infty$. Since $P-P_{ac}\geq 0$, we have $\ddbar f_{\ell}\geq (P_{ac})_{\ell}$, where $(P_{ac})_{\ell}$ is the convolution of the coefficients of $P_{ac}$.

Fix a constant $K>0$. Since $f\leq f_{\ell}$, the set $\{ f>-K\}$ is contained in the open set $\{ f_{\ell}>-K\}$, on which $\max \{ f_{\ell},-K\} =f_{\ell}$. Denote by $1_{\{ f>-K\} }$ the characteristic function of the set $\{ f>-K\}$. We have
$$ \big( \ddbar \max \{ f_{\ell},-K\} \big)^n \geq 1_{\{ f>-K\} }\big( (P_{ac})_{\ell}\big)^n . $$
Integrate both sides against a nonnegative smooth function with compact support, and let $\ell \rightarrow \infty$. The functions $\max \{ f_{\ell},-K\}$ are locally bounded and decrease to $\max \{ f,-K\}$, so the left hand side converges by the theorem of Bedford and Taylor \cite[Theorem 2.1]{BT}. On the right hand side, $(P_{ac})_{\ell}$ converges to $P_{ac}$ almost everywhere, so we can use Fatou's lemma. As a result, we get
$$ \big( \ddbar \max \{ f,-K\} \big)^n \geq 1_{\{ f>-K\} }(P_{ac})^n . $$

To relate the left hand side to $\langle P^n\rangle$, write $\phi =f+f_0$ in the ball, where $f_0$ is smooth, and let $\tilde{f}_0$ be a smooth function on $M^n$ which is equal to $f_0$ on a smaller ball. Then $\phi_K=\max \{ \phi ,\tilde{f}_0-K\}$ is a bounded quasi-plurisubharmonic function on $M^n$, and on the smaller ball we have $\theta +\ddbar \phi_K=\ddbar \max \{ f,-K\}$. Since $\phi_K=\phi$ on the plurifine open set $\{ f>-K\}$ of the smaller ball, by the two properties in \cite[Theorem A]{BGL}, namely that the product agrees with that of Bedford-Taylor for bounded potentials and that it is local in the plurifine topology, we get
$$ 1_{\{ f>-K\} }\langle P^n\rangle = 1_{\{ f>-K\} } \big( \ddbar \max \{ f,-K\} \big)^n \geq 1_{\{ f>-K\} }(P_{ac})^n . $$
Let $K\rightarrow \infty$. The set $\{ f=-\infty \}$ has Lebesgue measure zero and is not charged by $\langle P^n\rangle$, so we get $\langle P^n\rangle \geq (P_{ac})^n$ on the smaller ball. Since $M^n$ is covered by such balls, the lemma is proved.
\end{proof}

Now we are ready to prove Theorem \ref{thm1}.

\begin{proof}[{\bf Proof of Theorem \ref{thm1}.}]
Let $M^n$ be a compact complex manifold which admits a balanced metric $h$ and a pluriclosed metric $g_0$. Since $M^n$ is K\"ahlerian if and only if each of its connected components is, we may assume that $M^n$ is connected. Also, we may assume that $n\geq 2$, as any metric is K\"ahler when $n=1$. After multiplying $h$ and $g_0$ by positive constants, we may assume that (\ref{normal}) holds. So Theorem \ref{thm2} can be applied.

First we show that $M^n$ has the bounded mass property. Let $f$ be any smooth real function on $M^n$ with $\omega_0+\ddbar f\geq 0$. For $0<t<1$, take the real $1$-form $a=\frac{\sqrt{-1}}{2}t(\dbar f-\partial f)$. We have
$$ \omega_0+(da)^{1,1} = \omega_0+t\ddbar f = (1-t)\omega_0+t(\omega_0+\ddbar f) >0 . $$
So this form belongs to ${\mathcal H}$, and its volume is at most $V$. Letting $t\rightarrow 1$, we get $\int_M(\omega_0+\ddbar f)^n\leq V<\infty$ by part (i) of Theorem \ref{thm2}. Hence $M^n$ has the bounded mass property.

Next, let $P$ be the closed positive $(1,1)$-current given by part (ii) of Theorem \ref{thm2}. By Lemma \ref{lemma15} we have
$$ \int_M\langle P^n\rangle \geq \int_M(P_{ac})^n\geq \frac{V}{16}\int_M\omega_h^n = \frac{V}{16}>0 . $$
So by \cite[Corollary 3.23]{BGL} we know that $M^n$ belongs to Fujiki's class ${\mathcal C}$, namely, it is bimeromorphic to a compact K\"ahler manifold. On the other hand, $g_0$ is a smooth pluriclosed metric on $M^n$. By the theorem of Chiose \cite[Theorem 2.2]{Chiose}, any compact complex manifold in class ${\mathcal C}$ which admits a pluriclosed metric is K\"ahlerian. So $M^n$ admits a K\"ahler metric. This completes the proof of Theorem \ref{thm1}.
\end{proof}

\vs

\noindent\textbf{Acknowledgments.}
We would like to thank Jeff Streets and Fabio Podest\`a
for their interest and helpful suggestions.

\vs


\vspace{0.1cm}

\begin{thebibliography}{99}
\raggedbottom

\bibitem {AI} B. Alexandrov and S. Ivanov,  \emph{Vanishing theorems on Hermitian manifolds,} Differential Geom. Appl. {\bf 14} (2001), no.\,3, 251--265.

\bibitem{AN} R. Arroyo and M. Nicolini, \emph{SKT structures on nilmanifolds,}  Math.~Z. {\bf 302} (2022), no.\,2,  1307--1320.

\bibitem{BT} E. Bedford and B.A. Taylor, \emph{A new capacity for plurisubharmonic functions,} Acta Math. {\bf 149} (1982), 1--40.

\bibitem{Bismut} J.-M. Bismut, \emph{A local index theorem for non-K\"ahler manifolds,} Math. Ann. {\bf 284} (1989), no.\,4, 681--699.

\bibitem{BGL} S. Boucksom, V. Guedj and C.H. Lu, \emph{Volumes of Bott-Chern classes,} Peking Math. J., published online June 16, 2025, \href{https://doi.org/10.1007/s42543-025-00105-2}{doi:10.1007/s42543-025-00105-2}.

\bibitem{Cao} H.-D. Cao, \emph{Deformation of K\"ahler metrics to K\"ahler-Einstein metrics on compact K\"ahler manifolds,} Invent. Math. {\bf 81} (1985), no.\,2, 359--372.

\bibitem{CaoZ} K. Cao and F. Zheng, \emph{Fino-Vezzoni conjecture on Lie algebras with abelian ideals of codimension two,} Math.~Z. {\bf 307} (2024), no.\,2, Paper No.\,31.

\bibitem{CZ} S. Chen and F. Zheng, \emph{The Fino-Vezzoni conjecture on balanced Bismut torsion-parallel manifolds,} \mbox{\href{https://arxiv.org/abs/2608.13887}{arXiv:2608.13887}}.

\bibitem{CZP} S. Chen and F. Zheng, \emph{Hermitian connections with parallel torsion and the Fino-Vezzoni conjecture,} \mbox{\href{https://arxiv.org/abs/2609.27809}{arXiv:2609.27809}}.

\bibitem{Chiose}  I. Chiose, \emph{Obstructions to the existence of K\"ahler structures on compact complex manifolds,}
Proc. Amer. Math. Soc. {\bf 142} (2014), no.\,10, 3561--3568.

\bibitem{DP} S. Dinew and D. Popovici, \emph{A variational approach to SKT and balanced metrics,} J. Math. Pures Appl. {\bf 175} (2023), 237--268.

\bibitem{Evans} L.C. Evans, \emph{Classical solutions of fully nonlinear, convex, second-order elliptic equations,} Comm. Pure Appl. Math. {\bf 35} (1982), no.\,3, 333--363.

\bibitem{Fei} T. Fei, \emph{A construction of non-K\"ahler Calabi-Yau manifolds and new solutions to the Strominger system,}   Adv. Math. {\bf 302} (2016),  529--550.

\bibitem{FG04} A. Fino and G. Grantcharov, \emph{Properties of manifolds with skew-symmetric torsion and special
holonomy,} Adv. Math. {\bf 189} (2004), no.\,2,  439--450.

\bibitem{FGV} A. Fino, G. Grantcharov and L. Vezzoni, \emph{Astheno-K\"ahler and balanced structures on fibrations,} Int. Math. Res. Not. IMRN 2019, no.\,22, 7093--7117.

\bibitem{FP1} A. Fino and F. Paradiso, \emph{Generalized K\"ahler almost abelian Lie groups,} Ann. Mat. Pura Appl. (4) {\bf 200} (2021), no.\,4, 1781--1812.

\bibitem{FP2} A. Fino and F. Paradiso, \emph{Hermitian structures on a class of almost nilpotent solvmanifolds,} J. Algebra {\bf 609} (2022), 861--925.

\bibitem{FP3} A. Fino and F. Paradiso, \emph{Balanced Hermitian structures on almost abelian Lie algebras,} J. Pure Appl. Algebra {\bf 227} (2023), no.\,2, Paper No. 107186.

\bibitem{FV15} A. Fino and L. Vezzoni, \emph{Special Hermitian metrics on compact solvmanifolds,} J. Geom. Phys. {\bf 91} (2015), 40--53.

\bibitem {FV16}  A. Fino and L. Vezzoni, \emph{On the existence of balanced and SKT metrics on nilmanifolds,} Proc. Amer. Math. Soc. {\bf 144} (2016), no.\,6, 2455--2459.

\bibitem{FVflow} A. Fino and L. Vezzoni, \emph{A note on the pluriclosed flow on balanced manifolds with $c_1=0$,} Proc. Amer. Math. Soc., published electronically October 27, 2026, \href{https://doi.org/10.1090/proc/17950}{doi:10.1090/proc/17950}.

\bibitem {FSwann22}  M. Freibert and A. Swann, \emph{Two-step solvable SKT shears,} Math.~Z.  {\bf 299} (2021),  no.\,3--4,  1703--1739.

\bibitem {FSwann}  M. Freibert and A. Swann, \emph{Compatibility of balanced and SKT metrics on two-step solvable Lie groups,} Transform. Groups {\bf 30} (2025), no.\,1, 235--265.

\bibitem{FuLiYau}  J. Fu, J. Li and S.-T. Yau, \emph{Balanced metrics on non-K\"ahler Calabi-Yau threefolds,}  J. Differential
Geom. {\bf 90} (2012), no.\,1,  81--129.

\bibitem{FusiG} E. Fusi and G. Gentili, \emph{A Levi-type decomposition on two-step solvable Lie algebras with a complex structure,} \mbox{\href{https://arxiv.org/abs/2606.13553}{arXiv:2606.13553}}.

\bibitem{GJS} M. Garcia-Fernandez, J. Jordan and J. Streets, \emph{Non-K\"ahler Calabi-Yau geometry and pluriclosed flow,} J. Math. Pures Appl. {\bf 177} (2023), 329--367.

\bibitem {GPodesta} F. Giusti and F. Podest\`a, \emph{Real semisimple Lie groups and balanced metrics,} Rev. Mat. Iberoam.  {\bf 39} (2023), no.\,2, 711--729.

\bibitem{GZ} Y. Guo and F. Zheng, \emph{Streets-Tian conjecture on several special types of Hermitian manifolds,} Ann. Mat. Pura Appl. (4) {\bf 205} (2026), no.\,1, 101--118.

\bibitem{Ham} R.S. Hamilton, \emph{A matrix Harnack estimate for the heat equation,} Comm. Anal. Geom. {\bf 1} (1993), no.\,1, 113--126.

\bibitem{Huang} H. Huang, \emph{The Cauchy problem for fully nonlinear parabolic systems on manifolds,} \mbox{\href{https://arxiv.org/abs/1506.05030}{arXiv:1506.05030}}.

\bibitem{JS} J. Jordan and J. Streets, \emph{On a Calabi-type estimate for pluriclosed flow,} Adv. Math. {\bf 366} (2020), Paper No. 107097.

\bibitem{KKL} S. Kim, S. Kim and K.-A. Lee, \emph{Harnack inequality for nondivergent parabolic operators on Riemannian manifolds,} Calc. Var. Partial Differential Equations {\bf 49} (2014), no.\,1--2, 669--706.

\bibitem{Krylov} N.V. Krylov, \emph{Boundedly nonhomogeneous elliptic and parabolic equations,} Math. USSR-Izv. {\bf 20} (1983), no.\,3, 459--492.

\bibitem{Kwong} J. Kwong, \emph{The Fino-Vezzoni conjecture on homogeneous spaces,} \mbox{\href{https://arxiv.org/abs/2608.08665}{arXiv:2608.08665}}.

\bibitem {LiZ} Y. Li and F. Zheng, \emph{The Fino-Vezzoni conjecture in Hermitian geometry (in Chinese),} Sci. Sin. Math. {\bf 54} (2024), no.\,10, 1603--1614.

\bibitem{Otiman} A. Otiman, \emph{Special Hermitian metrics on Oeljeklaus-Toma manifolds,}  Bull. Lond. Math. Soc. {\bf 54} (2022),  no.\,2,  655--667.

\bibitem{Podesta} F. Podest\`a, \emph{Homogeneous Hermitian manifolds and special metrics,} Transform. Groups {\bf 23} (2018), no.\,4,
 1129--1147.

\bibitem{RT} G. Ren and K. Tang, \emph{A K\"ahler criterion for compact pluriclosed threefolds,} \mbox{\href{https://arxiv.org/abs/2612.20003}{arXiv:2612.20003}}.

\bibitem{Stein} E.M. Stein, \emph{Singular integrals and differentiability properties of functions,} Princeton Mathematical Series, No. 30, Princeton University Press, Princeton, NJ, 1970.

\bibitem{Streets} J. Streets, \emph{Pluriclosed flow, Born-Infeld geometry, and rigidity results for generalized K\"ahler manifolds,} Comm. Partial Differential Equations {\bf 41} (2016), no.\,2, 318--374.

\bibitem{Ssurvey} J. Streets, \emph{Pluriclosed flow and the geometrization of complex surfaces,} in \emph{Geometric Analysis: In Honor of Gang Tian's 60th Birthday}, Progr. Math., Vol.\,333, Birkh\"auser, Cham, 2020, 471--510.

\bibitem{SKahler} J. Streets, \emph{Pluriclosed flow on K\"ahler manifolds,} \mbox{\href{https://arxiv.org/abs/2611.11614}{arXiv:2611.11614}}.

\bibitem{ST} J. Streets and G. Tian, \emph{A parabolic flow of pluriclosed metrics,} Int. Math. Res. Not. IMRN 2010, no.\,16, 3101--3133.

\bibitem{STreg} J. Streets and G. Tian, \emph{Regularity results for pluriclosed flow,} Geom. Topol. {\bf 17} (2013), no.\,4, 2389--2429.


\bibitem  {Ugarte} L. Ugarte, \emph{Hermitian structures on six-dimensional nilmanifolds,} Transform. Groups {\bf 12} (2007), no.\,1, 175--202.

\bibitem{Verbitsky} M. Verbitsky, \emph{Rational curves and special metrics on twistor spaces,}  Geom. Topol. {\bf 18} (2014),
no.\,2, 897--909.

\bibitem {ZZ-pluriclosed} Q. Zhao and F. Zheng, \emph{Strominger connection and pluriclosed metrics,} J. Reine Angew. Math. {\bf 796} (2023), 245--267.

\bibitem {Zheng} F. Zheng, \emph{Constant holomorphic sectional curvature conjecture and Fino-Vezzoni conjecture,} Surv. Differ. Geom. {\bf 28} (2023), no.~1, 289--314.

\end{thebibliography}
\end{document}